\documentclass[11pt, reqno]{amsart}

\usepackage[utf8]{inputenc}
\usepackage[T1]{fontenc}
\usepackage[english]{babel}
\usepackage{amsmath, amsthm, amssymb, mathtools}
\usepackage[hmarginratio=1:1]{geometry}
\usepackage{enumitem}
\usepackage[hyphens]{url}
\usepackage[hidelinks]{hyperref}

\newcommand{\R}{\mathbb{R}}
\newcommand{\N}{\mathbb{N}}
\newcommand{\Z}{\mathbb{Z}}
\newcommand{\C}{\mathbb{C}}
\newcommand{\D}{\mathbb{D}}                 
\newcommand{\dd}{\mathrm{d}}
\newcommand{\HH}{\mathcal{H}}
\newcommand{\cA}{\mathcal{A}}               
\newcommand{\cS}{\mathcal{S}}               
\newcommand{\cU}{\mathcal{U}}               
\DeclareMathOperator{\tr}{tr}

\DeclareMathOperator{\im}{Im}

\newcommand{\DiskThmWeyl}{1.1}       
\newcommand{\DiskLemBessel}{4.4}     
\newcommand{\DiskRemJacobi}{4.5}     
\newcommand{\DiskSecLimits}{1.3}     

\newtheorem{theorem}{Theorem}[section]
\newtheorem{lemma}[theorem]{Lemma}
\newtheorem{proposition}[theorem]{Proposition}
\newtheorem{corollary}[theorem]{Corollary}
\newtheorem{definition}[theorem]{Definition}
\theoremstyle{remark}
\newtheorem{remark}[theorem]{Remark}
\numberwithin{equation}{section}
\begin{document}

\title[Exact Weyl formula for rectifiable Jordan domains]{Exact Weyl formula for rectifiable Jordan domains}

\author{Matthias Baur}
\address{Institute of Analysis, Dynamics and Modeling, Department of Mathematics, University of Stuttgart, Pfaffenwaldring 57, 70569 Stuttgart, Germany}
\email{matthias.baur@mathematik.uni-stuttgart.de}


\begin{abstract}
Let $\Omega\subset\R^2$ be a bounded domain whose boundary is a rectifiable Jordan curve. We show that Weyl's law for the Dirichlet
Laplacian on $\Omega$ holds as an exact identity: the number of eigenvalues not exceeding $\lambda$ is equal to
\[
\frac{|\Omega|}{4\pi}\lambda-\frac1{2\pi}\sum_j\theta_j(\lambda),
\]
where $e^{i\theta_j(\lambda)}$, $\theta_j(\lambda)\in(0,2\pi)$, are the eigenvalues different from $1$ of the adjoint of the boundary monodromy of $\Omega$ at wave number $\sqrt\lambda$, a unitary operator on $\ell^2(\N_0)$ which was recently introduced by Tang and Wang in their work on P\'olya's conjecture. For the disk the identity reduces to the exact Weyl formula in terms of the zeros of the Bessel function with respect to its order which was recently obtained by the author. The proof combines the exact formula for the disk, a monotonicity principle for the eigenphases under domain growth and a link between the eigenphases and the Dirichlet eigenvalues which is due to Tang and Wang and for which we give a condensed proof.
\end{abstract}

\maketitle

\section{Introduction and main result}\label{sec:intro}

\subsection{Weyl's law and P\'olya's conjecture}\label{sec:intro_weyl}

Let $\Omega\subset\R^2$ be a bounded domain and let $-\Delta_\Omega$ denote the Dirichlet Laplacian on $\Omega$, that is, the
Friedrichs extension of $-\Delta$ on $C_0^\infty(\Omega)$. Its spectrum consists of eigenvalues
$0<\lambda_1(\Omega)\le\lambda_2(\Omega)\le\dots$, repeated according to multiplicity, and we write
\[
N_\Omega(\lambda):=\#\{n\in\N:\lambda_n(\Omega)\le\lambda\},\qquad\lambda\in\R,
\]
for the eigenvalue counting function.

Weyl's law \cite{Weyl} states that $N_\Omega(\lambda)=\frac{|\Omega|}{4\pi}\lambda\,(1+o(1))$ as $\lambda\to\infty$. P\'olya
conjectured that the leading term is in fact an upper bound for every $\lambda$,
\begin{equation}\label{eq:polya}
N_\Omega(\lambda)\le\frac{|\Omega|}{4\pi}\lambda,\qquad\lambda>0,
\end{equation}
and proved this for domains which tile the plane \cite{Polya}. For the disk the conjecture was proved by Filonov, Levitin,
Polterovich and Sher \cite{FLPS}. For bounded simply connected planar domains, a proof of \eqref{eq:polya} in its strict form has
recently been announced by Tang and Wang \cite{TangWang}.

The author has shown in \cite{BaurDisk} that for the disk Weyl's law can be turned into an exact identity. Let $D_R$ be the open disk of
radius $R>0$ centred at the origin, let $J_\nu$ be the Bessel function of order $\nu$, and for $x>0$ let
$\nu_1(x)>\nu_2(x)>\dots$ be the zeros of the function $\nu\mapsto J_\nu(x)$, which are real and simple. Then, by
\cite[Theorem~\DiskThmWeyl]{BaurDisk},
\begin{equation}\label{eq:disk}
N_{D_R}(\lambda)=\frac{|D_R|}{4\pi}\lambda-\sum_{m=1}^\infty\bigl\{\nu_m(R\sqrt\lambda)\bigr\},\qquad\lambda>0,
\end{equation}
where $\{t\}=t-\lfloor t\rfloor$ denotes the fractional part of $t\in\R$. Thus, for the disk the Weyl term is exact up to a
remainder which is explicit and has a sign, and \eqref{eq:polya} follows at once. The proof of \eqref{eq:disk} in \cite{BaurDisk}
relies on the separation of variables in polar coordinates and is therefore tied to the rotational symmetry of the disk, see
\cite[Section~\DiskSecLimits]{BaurDisk}.

The purpose of the present paper is to show that the identity \eqref{eq:disk} is nevertheless not a peculiarity of the disk. It is an instance of an exact formula of the same form which holds for every Jordan domain with rectifiable boundary.

\subsection{The boundary monodromy and the main result}\label{sec:intro_main}

The role of the numbers $2\pi\{\nu_m(R\sqrt\lambda)\}$ in \eqref{eq:disk} will be taken by the eigenphases of a unitary operator
on $\ell^2(\N_0)$ which is attached to the boundary curve of $\Omega$. This operator was introduced by Tang and Wang
\cite{TangWang}, and it is the central object in their proof of \eqref{eq:polya}. We recall its definition.

Let $\HH=\ell^2(\N_0)$ with standard orthonormal basis $(e_n)_{n\in\N_0}$ and inner product $\langle\cdot,\cdot\rangle$, linear in
the second argument. Let $S$ be the unilateral shift, $Se_n=e_{n+1}$, and let $P_0$ be the orthogonal projection onto $\C e_0$, so
that
\begin{equation}\label{eq:shift}
S^*S=I,\qquad SS^*=I-P_0,\qquad[S^*,S]=P_0 .
\end{equation}
We identify $\R^2$ with $\C$ and put $a\times b:=a_1b_2-a_2b_1=\im(\overline ab)$ for $a=a_1+ia_2$, $b=b_1+ib_2\in\C$. Fix a
wave number $k>0$. For $a\in\C$ let
\begin{equation}\label{eq:cA}
\cA(a):=-\frac{ik}{2}(aS^*+\overline aS).
\end{equation}
The map $\cA\colon\C\to\mathcal B(\HH)$, $a\mapsto\cA(a)$, is real-linear, and $\cA(a)$ is bounded and skew-adjoint with
$\|\cA(a)\|\le k|a|$.

A \emph{closed curve} is an absolutely continuous map $\gamma\colon[0,2\pi]\to\C$ with $\gamma(0)=\gamma(2\pi)$. Its length is
$\ell(\gamma)=\int_0^{2\pi}|\gamma'|\,\dd\varphi$ and its signed area is
$A(\gamma)=\frac12\int_0^{2\pi}\gamma\times\gamma'\,\dd\varphi$. The \emph{boundary transport} along $\gamma$ is the solution
$W_\gamma\colon[0,2\pi]\to\mathcal B(\HH)$ of
\begin{equation}\label{eq:transport}
W_\gamma(\varphi)=I+\int_0^\varphi\cA(\gamma'(s))\,W_\gamma(s)\,\dd s,\qquad\varphi\in[0,2\pi],
\end{equation}
and $V_\gamma:=W_\gamma(2\pi)$ is the \emph{monodromy} of $\gamma$. The operators $W_\gamma(\varphi)$ are unitary, and up to
unitary equivalence $V_\gamma$ depends neither on the parametrization of the curve nor on its base point $\gamma(0)$, see
Lemma~\ref{lem:transport}. The transport equation has the following origin, see \cite[Section~2]{TangWang}: if $u$ solves
$-\Delta u=k^2u$ in a neighbourhood of the curve and vanishes on the curve, then the normalized derivative sequence $y=(y_n)_{n\in\N_0}$ with $y_n=(2i/k)^{n+1}\,\partial^{n+1}u\circ\gamma$ and $\partial=\frac12(\partial_{x_1}-i\partial_{x_2})$ formally
satisfies $y'=\cA(\gamma')y$.

We call a bounded domain $\Omega\subset\C$ a \emph{rectifiable Jordan domain} if $\partial\Omega$ is a rectifiable Jordan curve,
and an \emph{analytic Jordan domain} if $\Omega=F(\D)$ for a map $F$ which is holomorphic and injective in a neighbourhood of
$\overline\D$. Equivalently, $\partial\Omega$ is a regular real-analytic Jordan curve \cite[Proposition 3.1]{Pommerenke}. For a fixed $k$ and a rectifiable Jordan domain $\Omega$ we put
\[
U_\Omega:=V_\gamma^*,
\]
where $\gamma$ is any positively oriented absolutely continuous parametrization of $\partial\Omega$. Here a parametrization
of a Jordan curve is called \emph{positively oriented} if it has winding number $1$ around the points of the interior of the
curve. As explained above, $U_\Omega$ is up to unitary equivalence independent of the specific parametrization $\gamma$ chosen.

Finally, let $\cU(\HH)$ denote the unitary operators on $\HH$, and let $U\in\cU(\HH)$ be such that $U-I$ is compact. Then $U$ has
an orthonormal basis of eigenvectors, and every point of $\sigma(U)\setminus\{1\}$ is an isolated eigenvalue of finite
multiplicity. The \emph{eigenphases} of $U$ are the numbers $\theta\in(0,2\pi)$ with $e^{i\theta}\in\sigma(U)$, repeated
according to multiplicity. We denote them by $(\theta_j)_j$. With this notation, our main result is the following.

\begin{theorem}\label{thm:main}
Let $\Omega\subset\R^2$ be a rectifiable Jordan domain, let $\lambda>0$, and let $U_\Omega$ be defined with wave number
$k=\sqrt\lambda$. Then $U_\Omega-I$ is trace class, the eigenphases $\theta_j=\theta_j(\lambda)$ of $U_\Omega$ satisfy
$\sum_j\theta_j<\infty$, and
\begin{equation}\label{eq:main}
N_\Omega(\lambda)=\frac{|\Omega|}{4\pi}\lambda-\frac1{2\pi}\sum_j\theta_j(\lambda) .
\end{equation}
In other words, the eigenvalues of the adjoint of the boundary monodromy of $\Omega$ different from $1$ are $e^{i\theta_j(\lambda)}$,
$\theta_j(\lambda)\in(0,2\pi)$, and the remainder in Weyl's law is, up to a constant factor, the sum of their phases.
\end{theorem}

The proof of Theorem~\ref{thm:main} is carried out in the framework of \cite{TangWang}: the boundary transport, its monodromy,
the area formula and the link between the eigenphases of $U_\Omega$ and the Dirichlet eigenvalues of $\Omega$ are due to Tang
and Wang. Logically, however, the present paper does not depend on \cite{TangWang}. Every statement from there that we use is
proved below, in part by different arguments: the area formula in Lemma~\ref{lem:curvature}, the trace class property and the
finiteness of the number of eigenphases away from $0$ in Corollary~\ref{cor:analytic}, and the link to the Dirichlet problem
in Proposition~\ref{prop:TW}. Apart from textbook results on conformal maps, Hardy spaces and the continuity of Dirichlet
eigenvalues under domain perturbations, and the density of Herglotz wave functions \cite{Weck}, the only external input is the
exact formula \eqref{eq:disk} for the disk from \cite{BaurDisk}. It enters through Lemma~\ref{lem:disk} and is needed
only for the inequality ``$\ge$'' in \eqref{eq:main}, see Remark~\ref{rem:nodisk}. We describe the overall strategy in
Section~\ref{sec:intro_strategy}.

Since the eigenphases are positive, the exact Weyl formula \eqref{eq:main} directly implies P\'olya's inequality \eqref{eq:polya} for rectifiable Jordan
domains. The inequality, in its strict form, has to be credited to \cite{TangWang}. What is really new here is the identity \eqref{eq:main}. It has two further consequences. First, the function
$\lambda\mapsto\sum_j\theta_j(\lambda)$ is necessarily piecewise linear: it increases with slope $|\Omega|/2$ between consecutive
Dirichlet eigenvalues and drops by $2\pi m$ at every eigenvalue of multiplicity $m$. Second, \eqref{eq:main} gives a new way to describe the remainder in Weyl's law. Bounds on the remainder are equivalent to bounds on the phase sum.

\subsection{The disk}\label{sec:intro_disk}

For $x>0$ let $T_x$ be the Jacobi operator on $\ell^2(\N)$ given by
\begin{equation}\label{eq:Tx}
(T_xu)_j=\tfrac x2 u_{j-1}-ju_j+\tfrac x2  u_{j+1},\qquad j\in\N,\quad u_0:=0,
\end{equation}
with domain $\{u\in\ell^2(\N):(ju_j)_j\in\ell^2(\N)\}$. Its eigenvalues are exactly the zeros $\nu_m(x)$, $m\in\N$, of
$\nu\mapsto J_\nu(x)$, see \cite[Remark~\DiskRemJacobi]{BaurDisk}. In Section~\ref{sec:disk} we show that, at wave
number $k=\sqrt{\lambda}$, the operator $U_{D_R}$ is unitarily equivalent to $e^{2\pi iT_x}$ where $x=kR$. Hence the eigenphases of $U_{D_R}$ are
the non-zero numbers among $2\pi\{\nu_m(R\sqrt\lambda)\}$, $m\in\N$, and for $\Omega=D_R$ the identity \eqref{eq:main} is
\eqref{eq:disk}. Theorem~\ref{thm:main} does not give a new proof of \eqref{eq:disk}, however, since \eqref{eq:disk} enters its
proof.

\subsection{Strategy of the proof and organization of the paper}\label{sec:intro_strategy}

We fix $k>0$ and put 
\begin{align*}
    M(\Omega):=\frac{|\Omega|k^2}{4\pi}-\frac1{2\pi}\sum_j\theta_j
\end{align*}
for the right-hand side of \eqref{eq:main} with $\lambda=k^2$. We have to show that $M(\Omega)=N_\Omega(k^2)$.

In Section~\ref{sec:transport} we prove an area formula: if a family of closed curves bounding domains $\Omega_t$ is increasing with $t$ in the sense of set inclusion, then, after a unitary conjugation, the operators $U_t=U_{\Omega_t}$ satisfy
$\partial_tU_t=iQ_tU_t$ with trace class operators $Q_t\ge0$ whose trace is $\frac{k^2}2$ times the rate at which area is swept
out. For families generated by a conformal map this is due to \cite{TangWang}. In Section~\ref{sec:paths} we derive from this
equation alone that eigenphases of $U_t$ can only move forward and that $M(\Omega_t)$ is an integer which increases exactly by the number
of eigenphases reaching $2\pi$. Section~\ref{sec:analytic} links the eigenphases to the Dirichlet problem: if $k^2$ is a
Dirichlet eigenvalue of multiplicity $m$ of an analytic Jordan domain, then at least $m$ eigenphases of slightly smaller domains
are close to $2\pi$. This is \cite[Proposition~5.3]{TangWang} for which we give a shorter proof.
In Section~\ref{sec:monotonicity} we combine these facts into a monotonicity principle: along a continuous increasing family of
analytic Jordan domains, $M$ grows by at least the multiplicity of $k^2$ whenever $k^2$ is a Dirichlet eigenvalue of the
current domain, see Proposition~\ref{prop:nested}. Consequently, $M(\Omega)-N_\Omega(k^2)$ cannot decrease along such a family. Section~\ref{sec:disk} treats the disk, where $M(D_R)=N_{D_R}(k^2)$  by \eqref{eq:disk}.
Theorem~\ref{thm:main} is proved in Section~\ref{sec:proof}. For analytic Jordan domains, the idea is the following. Growing an analytic Jordan domain $\Omega$ from small domains, where
$M=N=0$, gives $M(\Omega)\ge N_\Omega(k^2)$ by the monotonicity principle of Section~\ref{sec:monotonicity}, and growing $\Omega$ further into a larger disk results in the reverse inequality $M(\Omega)\le N_\Omega(k^2)$ again by the monotonicity principle. Hence, $M(\Omega) = N_\Omega(k^2)$. General rectifiable
Jordan domains are finally treated by approximation from outside along the level curves of an exterior conformal map. 

We remark that in \cite{TangWang}, P\'olya's inequality is obtained from the positivity of $Q_t$ and the trace identity by means of a Ky Fan
estimate. Sections~\ref{sec:transport}-\ref{sec:monotonicity} reprove and refine it in the form $N_\Omega(k^2)\le M(\Omega)$. The reverse inequality is where the exact formula for the disk enters. 

\section{Boundary transport and the area formula}\label{sec:transport}

Throughout Sections~\ref{sec:transport}-\ref{sec:proof} the wave number $k>0$ is fixed. We first prove elementary properties of
the boundary transport $W_\gamma$ defined by \eqref{eq:transport}.

\begin{lemma}\label{lem:transport}
Let $\gamma$ and $\tilde\gamma$ be closed curves.
\begin{enumerate}[label=\textup{(\roman*)}]
\item Equation \eqref{eq:transport} has a unique continuous solution. $W_\gamma(\varphi)$ is unitary for every $\varphi$, and
\[
\|W_\gamma(\varphi)-W_{\tilde\gamma}(\varphi)\|\le k\int_0^{\varphi}|\gamma'-\tilde\gamma'|\,\dd s,\qquad\varphi\in[0,2\pi].
\]
\item Let $L(\varphi):=\int_0^\varphi|\gamma'|\,\dd s$, let $\sigma\colon[0,\ell(\gamma)]\to\C$ be the parametrization of $\gamma$
by arc length, so that $\gamma=\sigma\circ L$, and let $W_\sigma$ be the solution of \eqref{eq:transport} for $\sigma$ on
$[0,\ell(\gamma)]$. Then $W_\gamma=W_\sigma\circ L$. In particular, $V_\gamma=W_\sigma(\ell(\gamma))$ does not depend on the
parametrization of the oriented curve with base point $\gamma(0)$.
\item If $\gamma$ is extended $2\pi$-periodically and $\tilde\gamma(\varphi)=\gamma(\varphi+\varphi_0)$ for some
$\varphi_0\in[0,2\pi]$, then $V_{\tilde\gamma}=W_\gamma(\varphi_0) V_\gamma W_\gamma(\varphi_0)^*$, so $V_{\tilde\gamma}$ is unitarily equivalent to $V_{\gamma}$.
\end{enumerate}
\end{lemma}

\begin{proof}
(i) Since $\|\cA(\gamma')\|\le k|\gamma'|\in L^1(0,2\pi)$, existence and uniqueness follow by Picard iteration. We abbreviate $W=W_\gamma$. Then $W$ is
absolutely continuous with 
$$W'=\cA(\gamma')W$$ 
almost everywhere. As $\cA(\gamma')$ is skew-adjoint, $(W^*W)'=(W^*)'W+ W^*W'=W^*\cA(\gamma')^*W+W^*\cA(\gamma')W=0$, hence
$W^*W=I$ on $[0,2\pi]$, i.e.~$W$ is an isometry for any $\varphi\in[0,2\pi]$. Moreover, $W(\varphi_0)$ is surjective for every $\varphi_0\in(0,2\pi]$. Indeed, let $V$ be the solution of
$V'=\cA(\gamma')V$ on $[0,\varphi_0]$ starting from the right
endpoint with $V(\varphi_0)=I$, which exists by Picard iteration. Then $WV(0)$ and $V$ solve the same equation and coincide at $\varphi=0$. By uniqueness they coincide on
$[0,\varphi_0]$, and at $\varphi=\varphi_0$ we obtain $W(\varphi_0)V(0)=V(\varphi_0)=I$. Thus $W(\varphi_0)$ is surjective. Since a surjective isometry is unitary, we have shown that $W(\varphi)$ is unitary for any $\varphi\in[0,2\pi]$.

For the estimate we note that $W_\gamma^*W_{\tilde\gamma}$ is absolutely continuous with value $I$ at $\varphi=0$ and, since $\cA$ is real-linear,
$$(W_\gamma^*W_{\tilde\gamma})'=-W_\gamma^*\cA(\gamma')W_{\tilde\gamma} +W_\gamma^* \cA(\tilde\gamma')W_{\tilde\gamma} =W_\gamma^*\,\cA(\tilde\gamma'-\gamma')\,W_{\tilde\gamma}$$
almost everywhere. As $W_\gamma$ and
$W_{\tilde\gamma}$ are unitary and $\|\cA(a)\|\le k|a|$, integration gives
\[
\|W_{\tilde\gamma}(\varphi)-W_\gamma(\varphi)\|=\|W_\gamma(\varphi)^*W_{\tilde\gamma}(\varphi)-I\|
\le\int_0^\varphi\|\cA(\tilde\gamma'-\gamma')\|\,\dd s\le k\int_0^\varphi|\tilde\gamma'-\gamma'|\,\dd s .
\]

(ii) The function $W_\sigma$ is Lipschitz continuous, and $L$ is absolutely continuous and non-decreasing. Hence
$W_\sigma\circ L$ is absolutely continuous. Let $N\subset[0,\ell(\gamma)]$ be the set of measure zero outside of which $\sigma$
and $W_\sigma$ are differentiable with $W_\sigma'=\cA(\sigma')W_\sigma$. For almost every $\varphi$ we have either $L'(\varphi)=0$ or $L(\varphi)\notin N$. Indeed, the set of all $\varphi$ with
$L(\varphi)\in N$ is mapped by $L$ into the set $N$ of measure zero, and therefore $L'=0$ almost everywhere on this set
\cite{SerrinVarberg}. If $L(\varphi)\notin N$, then $W_\sigma$ and $\sigma$ are differentiable at $L(\varphi)$, and the chain
rule and the real-linearity of $\cA$ give
$$(W_\sigma\circ L)'=\cA(\sigma'\circ L)(W_\sigma\circ L)L'=\cA((\sigma'\circ L)\,L')\,W_\sigma\circ L=\cA(\gamma')\,W_\sigma\circ L$$
at $\varphi$, where we used $\gamma'=(\sigma\circ L)'=(\sigma'\circ L)\,L'$. If $L'(\varphi)=0$, then
$\|W_\sigma(L(\varphi+h))-W_\sigma(L(\varphi))\|\le k\,|L(\varphi+h)-L(\varphi)|=o(h)$ and
$|\gamma(\varphi+h)-\gamma(\varphi)|\le|L(\varphi+h)-L(\varphi)|=o(h)$ as $h\to0$, because $W_\sigma$ and $\sigma$ are Lipschitz
continuous. Hence $(W_\sigma\circ L)'(\varphi)=0$ and $\gamma'(\varphi)=0$, so that both sides of the identity vanish. Thus
$W_\sigma\circ L$ is absolutely continuous with $(W_\sigma\circ L)'=\cA(\gamma')\,W_\sigma\circ L$ almost everywhere and
$W_\sigma(L(0))=I$, and the claim follows from the uniqueness in (i).

(iii) Since $\gamma(0)=\gamma(2\pi)$, the periodic extension of $\gamma$ is locally absolutely continuous and $\gamma'$ is
$2\pi$-periodic. Let $W_\gamma$ also denote the unique solution of $W'=\cA(\gamma')W$, $W(0)=I$, on $[0,4\pi]$. The functions
$\varphi\mapsto W_\gamma(\varphi+2\pi)$ and $\varphi\mapsto W_\gamma(\varphi)V_\gamma$ both solve $X'=\cA(\gamma')X$ on
$[0,2\pi]$, the first one because $\gamma'$ is periodic, and both are equal to $V_\gamma$ at $\varphi=0$. By uniqueness,
\begin{align} \label{eq:W_gamma-shift_2pi}
 W_\gamma(\varphi+2\pi)=W_\gamma(\varphi)V_\gamma,\qquad\varphi\in[0,2\pi].   
\end{align}

Similarly, since $\tilde\gamma'(\varphi)=\gamma'(\varphi+\varphi_0)$, the function
$X(\varphi)=W_\gamma(\varphi+\varphi_0)W_\gamma(\varphi_0)^*$ solves $X'=\cA(\tilde\gamma')X$, and $X(0)=I$ because
$W_\gamma(\varphi_0)$ is unitary. As $W_{\tilde\gamma}$ solves the same initial value problem, $X=W_{\tilde\gamma}$ by uniqueness, and for $\varphi=2\pi$ we obtain with \eqref{eq:W_gamma-shift_2pi}
$$V_{\tilde\gamma}=W_{\tilde\gamma}(2\pi)=W_\gamma(\varphi_0+2\pi)W_\gamma(\varphi_0)^*=W_\gamma(\varphi_0)V_\gamma W_\gamma(\varphi_0)^*.$$
\end{proof}

The following lemma is an area formula for families of closed curves. For the family
$\gamma_r(\varphi)=F(re^{i\varphi})$ with a conformal map $F$ it is \cite[Lemma~3.1 and Proposition~3.2]{TangWang}. The proof
given there applies to arbitrary families of closed curves, and we include it for completeness. We write $\cS_1$ for the trace
class on $\HH$ with norm $\|\cdot\|_1$, and $\Pi_\xi:=\langle\xi,\cdot\rangle\xi$ for $\xi\in\HH$, which is the orthogonal projection
onto $\C\xi$ if $\|\xi\|=1$.

\begin{lemma} \label{lem:curvature}
Let $\gamma\colon[a,b]\times[0,2\pi]\to\C$, $(t,\varphi)\mapsto\gamma_t(\varphi)$, be of class $C^2$ with
$\gamma_t(0)=\gamma_t(2\pi)$ for all $t$. Put
\[
J(t,\varphi):=\partial_t\gamma_t(\varphi)\times\partial_\varphi\gamma_t(\varphi),
\]
let $R\colon[a,b]\to\cU(\HH)$ be a solution of $\partial_tR_t=\cA(\partial_t\gamma_t(0))\,R_t$, and let
\[
W_t:=W_{\gamma_t},\qquad V_t:=V_{\gamma_t},\qquad U_t:=R_t^*\,V_t^*\,R_t .
\]
\begin{enumerate}[label=\textup{(\roman*)}]
\item The map $t\mapsto U_t$ is continuously differentiable in operator norm, and 
$$\partial_tU_t=iQ_tU_t$$
with
\begin{equation}\label{eq:Q}
Q_t:=\frac{k^2}2\int_0^{2\pi}J(t,\varphi)\Pi_{\xi_{t,\varphi}}\,\dd\varphi,\qquad\xi_{t,\varphi}:=R_t^*W_t(\varphi)^*e_0 .
\end{equation}
\item $Q_t$ is self-adjoint and trace class, $t\mapsto Q_t$ is continuous in trace norm, and
\[
\|Q_t\|_1\le\frac{k^2}2\int_0^{2\pi}|J(t,\varphi)|\,\dd\varphi,\qquad
\tr Q_t=\frac{k^2}2\int_0^{2\pi}J(t,\varphi)\,\dd\varphi=\frac{k^2}2\,\frac{\dd}{\dd t}A(\gamma_t).
\]
\item If $J\ge0$, then $Q_t\ge0$ for all $t$.
\end{enumerate}
\end{lemma}

\begin{proof}
(i) We suppress the arguments and write $\partial_\varphi\gamma$ and $\partial_t\gamma$ for the partial derivatives of
$(t,\varphi)\mapsto\gamma_t(\varphi)$. Since $\cA$ is real-linear and $\gamma$ is $C^2$, the maps $\cA(\partial_\varphi\gamma)$
and $\cA(\partial_t\gamma)$ are $C^1$ with values in the bounded skew-adjoint operators,
\[
\partial_t\cA(\partial_\varphi\gamma)=\cA(\partial_t\partial_\varphi\gamma)=\partial_\varphi\cA(\partial_t\gamma).
\]
Moreover, for $a=a_1+ia_2\in\C$ we have $\cA(a)=a_1X+a_2Y$ with $X:=-\frac{ik}2(S+S^*)$ and $Y:=\frac k2(S^*-S)$. Hence, by
\eqref{eq:shift},
\[
[\cA(a),\cA(b)]=(a\times b)\,[X,Y]=\frac{ik^2}{2}\,(a\times b)\,P_0,\qquad a,b\in\C ,
\]
and in particular
\[
\bigl[\cA(\partial_\varphi\gamma),\cA(\partial_t\gamma)\bigr]=-\frac{ik^2}{2}J P_0 .
\]
The operators $W_t$ solve the linear equation $\partial_\varphi W=\cA(\partial_\varphi\gamma)W$ with $W_t(0)=I$, whose
coefficient is $C^1$ in $(t,\varphi)$ with respect to the operator norm. By the standard results on the dependence of solutions of
differential equations on parameters, see e.g.\ \cite[Section~10.7]{Dieudonne},
the map $(t,\varphi)\mapsto W_t(\varphi)$ is $C^1$ in operator norm, and $\partial_tW$ is the solution of the equation which is
obtained by differentiating with respect to $t$, that is, $\partial_tW_t(0)=0$ and
$\partial_\varphi\partial_tW=\cA(\partial_t\partial_\varphi\gamma)W+\cA(\partial_\varphi\gamma)\partial_tW$. Using
$\partial_\varphi W=\cA(\partial_\varphi\gamma)W$ and $\partial_\varphi W^*=-W^*\cA(\partial_\varphi\gamma)$ we find
\begin{align*}
\partial_\varphi(W^*\partial_tW)&=W^*\cA(\partial_t\partial_\varphi\gamma)W,\\
\partial_\varphi(W^*\cA(\partial_t\gamma)\,W)
&=W^*\Bigl(\cA(\partial_t\partial_\varphi\gamma)-\bigl[\cA(\partial_\varphi\gamma),\cA(\partial_t\gamma)\bigr]\Bigr)W ,
\end{align*}
and therefore
\[
\partial_\varphi(W^*\partial_tW-W^*\cA(\partial_t\gamma)\,W)
=W^*\bigl[\cA(\partial_\varphi\gamma),\cA(\partial_t\gamma)\bigr]W=-\frac{ik^2}2\,J\,W^*P_0W .
\]
We integrate over $\varphi\in[0,2\pi]$. Since $W_t(0)=I$, $\partial_tW_t(0)=0$, $W_t(2\pi)=V_t$ and
$\partial_t\gamma_t(2\pi)=\partial_t\gamma_t(0)$, this gives
\begin{equation}\label{eq:dV}
V_t^*\,\partial_tV_t=V_t^*\,\cA(\partial_t\gamma_t(0))\,V_t-\cA(\partial_t\gamma_t(0))
-\frac{ik^2}2\int_0^{2\pi}J(t,\varphi)\,W_t(\varphi)^*P_0W_t(\varphi)\,\dd\varphi .
\end{equation}
Since $t\mapsto R_t$ and $t\mapsto V_t$ are continuously differentiable in operator norm, so is $t\mapsto U_t=R_t^*V_t^*R_t$.
As $\partial_tR_t=\cA(\partial_t\gamma_t(0)) R_t$, $\cA(\partial_t\gamma_t(0))$ is skew-adjoint and $U_t^*=R_t^*V_tR_t$, the
product rule gives
\begin{align*}
  (\partial_tU_t)\,U_t^* &=  \Bigl((\partial_tR_t)^*V_t^*R_t+R_t^*(\partial_t V_t)^*R_t + R_t^*V_t^*(\partial_tR_t)\Bigr)R_t^*V_tR_t\\
  &=R_t^*\Bigl(-\cA(\partial_t\gamma_t(0))+(\partial_tV_t)^*V_t+V_t^*\,\cA(\partial_t\gamma_t(0))\,V_t\Bigr)R_t .
\end{align*}
Taking adjoints in \eqref{eq:dV} and using $R_t^*W_t(\varphi)^*P_0W_t(\varphi)R_t=\Pi_{\xi_{t,\varphi}}$ gives
\[
(\partial_tU_t)\,U_t^*=\frac{ik^2}2\int_0^{2\pi}J(t,\varphi)\,R_t^*W_t(\varphi)^*P_0W_t(\varphi)R_t\,\dd\varphi=iQ_t ,
\]
hence, $\partial_tU_t=iQ_tU_t$.

(ii) Since $t\mapsto R_t$ and $(t,\varphi)\mapsto W_t(\varphi)$ map continuously into $\cU(\HH)$, the map $(t,\varphi)\mapsto\xi_{t,\varphi}$ is continuous with values in the unit sphere of $\HH$. Furthermore,
$\|\Pi_\xi-\Pi_\eta\|_1\le2\|\xi-\eta\|$ for unit vectors $\xi,\eta \in \HH$. Hence the integrand in \eqref{eq:Q} is continuous with values in
$\cS_1$, which gives the trace-norm continuity of $Q_t$, the bound on $\|Q_t\|_1$ and the first equality of the formula for $\tr Q_t$, as
$\tr\Pi_\xi=\|\xi\|^2=1$. Moreover, differentiating
$A(\gamma_t)=\frac12\int_0^{2\pi}\gamma_t(\varphi)\times\partial_\varphi\gamma_t(\varphi)\,\dd\varphi$ with respect to $t$ and using integration by parts on the second summand gives
\begin{align*}
 \frac{\dd}{\dd t}A(\gamma_t)&=\frac12\int_0^{2\pi}\Bigl(\partial_t\gamma_t(\varphi)\times\partial_\varphi\gamma_t(\varphi)
+\gamma_t(\varphi)\times\partial_\varphi\partial_t\gamma_t(\varphi)\Bigr)\,\dd\varphi \\
&=   \frac12\int_0^{2\pi}\Bigl(\partial_t\gamma_t(\varphi)\times\partial_\varphi\gamma_t(\varphi)
-\partial_\varphi\gamma_t(\varphi)\times\partial_t\gamma_t(\varphi)\Bigr)\,\dd\varphi \\
&=\int_0^{2\pi}J(t,\varphi)\,\dd\varphi .
\end{align*}
Here, we used that the boundary terms cancel since $\gamma_t(0)=\gamma_t(2\pi)$ and
$\partial_t\gamma_t(0)=\partial_t\gamma_t(2\pi)$ and the antisymmetry of the cross product.

(iii) Since $\Pi_\xi\ge0$ for any unit vector $\xi$, we have $Q_t\ge0$ if $J\ge0$.
\end{proof}

We call a family $\gamma$ as in Lemma~\ref{lem:curvature} \emph{positive} if $J\ge0$ on $[a,b]\times[0,2\pi]$. If the curves
$\gamma_t$ are positively oriented Jordan curves bounding domains $\Omega_t$, then $A(\gamma_t)=|\Omega_t|$, and $J$ is the
normal velocity of the boundary times $|\partial_\varphi\gamma_t|$. Thus positive families describe growing domains, and
$\int_s^t\tr Q_\tau\,\dd\tau=\frac{k^2}2(|\Omega_t|-|\Omega_s|)$.

\section{Unitary perturbations of the identity and positive paths}\label{sec:paths}

In this section we collect the operator-theoretic parts of the argument. Their application to the setting of analytic Jordan domains will only come into play at the end of the section. In the following we consider a certain class of paths in $\cU(\HH)$.

\begin{definition}\label{def:positive}
Let $a<b$. A map $U\colon[a,b]\to\cU(\HH)$, $t\mapsto U_t$, is called a \emph{positive path} if it is continuous in operator norm,
$U_a-I\in\cS_1$, and there is a map $Q\colon(a,b]\to\cS_1$, continuous in trace norm, with $Q_t\ge0$ and
$\int_a^b\tr Q_t\,\dd t<\infty$, such that
\begin{equation}\label{eq:path}
U_t-U_s=i\int_s^tQ_\tau U_\tau\,\dd\tau,\qquad a<s\le t\le b .
\end{equation}
\end{definition}

By Lemma~\ref{lem:curvature}, a positive family of closed curves on $[a,b]$ with
$U_a-I\in\cS_1$ gives rise to a positive path, with $t\mapsto Q_t$ continuous in trace norm on all of $[a,b]$. 

The integrand in \eqref{eq:path} is continuous with values in $\cS_1$, and $\|Q_\tau U_\tau\|_1=\tr Q_\tau$. Hence
$\|U_t-U_s\|_1\le\int_s^t\tr Q_\tau\,\dd\tau$ for $a<s\le t\le b$. This shows that $U_s-U_b$ converges in $\cS_1$ as $s\searrow a$,
and since $U_s\to U_a$ in operator norm, the limit is $U_a-U_b$. Consequently,
\begin{equation}\label{eq:tracebound}
U_t-I\in\cS_1\qquad\text{and}\qquad\|U_t-U_s\|_1\le\int_s^t\tr Q_\tau\,\dd\tau\qquad\text{for }a\le s\le t\le b,
\end{equation}
and $t\mapsto U_t$ is continuous on $[a,b]$ and continuously differentiable on $(a,b]$ with respect to the trace norm, with
$\partial_tU_t=iQ_tU_t$. 

To count eigenphases we use the following notation. For a unitary operator $U$ with $U-I$ compact and eigenphases
$(\theta_j)_j$ we set
\begin{equation}\label{eq:Theta}
\Theta(U):=\sum_j\theta_j\in[0,\infty],
\end{equation}
and for $\beta\in(0,2\pi)$,
\begin{equation*}
n_\beta(U):=\#\{j:\theta_j>\beta\}\in\N_0\cup\{\infty\}.
\end{equation*}
Since $U-I$ is assumed to be compact, the eigenphases can accumulate only at $0$ and at $2\pi$. If $U-I\in\cS_1$, then $\sum_j|e^{i\theta_j}-1|=\|U-I\|_1<\infty$,
and therefore $\Theta(U)<\infty$ if and only if $n_\beta(U)<\infty$ for one, or equivalently for all, $\beta\in(0,2\pi)$.

All further properties of positive paths we need will be derived from one formula for the trace of functions of $U_t$. For a function
$g$ on the unit circle $\mathbb T$ we write $g'(e^{i\theta}):=\frac{\dd}{\dd\theta}(g(e^{i\theta}))$, and $C^1(\mathbb T)$ denotes the complex-valued functions $g$ on $\mathbb T$ for which $\theta\mapsto g(e^{i\theta})$ is continuously differentiable.

\begin{lemma}[Trace formula]\label{lem:trace}
Let $g\in C^1(\mathbb T)$ with $g(1)=0$.
\begin{enumerate}[label=\textup{(\roman*)}]
\item Let $U\in\cU(\HH)$ with $U-I\in\cS_1$ and eigenphases $(\theta_j)_j$. Then $g(U)\in\cS_1$, the series
$\sum_jg(e^{i\theta_j})$ converges absolutely, and $\tr g(U)=\sum_jg(e^{i\theta_j})$.
\item Let $U$ be a positive path on $[a,b]$. Then
\[
\tr g(U_t)-\tr g(U_s)=\int_s^t\tr(g'(U_\tau)Q_\tau)\,\dd\tau,\qquad a\le s\le t\le b .
\]
\end{enumerate}
\end{lemma}

\begin{proof}
(i) Since $g(1)=0$, we have
$g(e^{i\theta})=\int_0^\theta g'(e^{it})\,\dd t=-\int_\theta^{2\pi}g'(e^{it})\,\dd t$ and therefore
$|g(e^{i\theta})|\le\|g'\|_\infty\min\{\theta,2\pi-\theta\}\le\frac\pi2\|g'\|_\infty|e^{i\theta}-1|$ for $\theta\in[0,2\pi)$. The
operator $g(U)$ is diagonal in an eigenbasis of $U$, with eigenvalues $g(e^{i\theta_j})$ and $g(1)=0$, and
$\sum_j|e^{i\theta_j}-1|=\|U-I\|_1$. Therefore, $g(U)\in \cS_1$ with $\|g(U)\|_1=\sum_j|g(e^{i\theta_j})|\le\frac\pi2\|g'\|_\infty\|U-I\|_1$ and $\tr g(U)=\sum_jg(e^{i\theta_j})$.

(ii) Let first $g(z)=z^n-1$ with $n\in\Z$. Since $U$ is a positive path on $[a,b]$ and satisfies \eqref{eq:path}, $t\mapsto U_t$ is continuously differentiable on $(a,b]$ with respect to
the trace norm, with $\partial_tU_t=iQ_tU_t$ and hence $\partial_tU_t^*=-iU_t^*Q_t$. At $t=b$ this is a one-sided derivative,
and $t=a$ is excluded because $Q$ is only defined on $(a,b]$. Since $\|ABC\|_1\le\|A\|\,\|B\|_1\,\|C\|$, the product rule shows
that $t\mapsto U_t^n$ is continuously differentiable on $(a,b]$ with respect to the trace norm as well, where
$U_t^n=(U_t^*)^{|n|}$ for $n<0$. By the product rule, the cyclicity of the trace, $\partial_tU_t=iQ_tU_t$ and $\partial_tU_t^*=-iU_t^*Q_t$,
\[
\partial_t\tr(U_t^n-I)=in\,\tr(U_t^nQ_t)=\tr(g'(U_t)Q_t),\qquad t\in(a,b].
\]
Since the right-hand side is continuous in $t$, the fundamental theorem of calculus gives
\[
\tr g(U_t)-\tr g(U_s)=\int_s^t\tr(g'(U_\tau)\,Q_\tau)\,\dd\tau\qquad\text{for }a<s\le t\le b .
\]
We check the validity of the above trace formula also when $s\searrow a$. On the left-hand side, $\|U_s^n-U_a^n\|_1\le|n|\,\|U_s-U_a\|_1\to0$ by \eqref{eq:tracebound}, hence
$\tr g(U_s)\to\tr g(U_a)$. On the right-hand side, $|\tr(g'(U_\tau)\,Q_\tau)|\le|n|\tr Q_\tau$, which is integrable over $(a,b]$. Thus the trace formula holds for $a\le s\le t\le b$. 

Finally, every trigonometric polynomial $p$ with $p(1)=0$ can be written as
$p(z)=\sum_{|n|\le N}c_n(z^n-1)$ with $c_n\in\C$, and both sides of the trace formula are linear in $g$. Hence the formula holds for
all trigonometric polynomials which vanish at $1$. For general $g$ let $g_N:=\sigma_Ng-(\sigma_Ng)(1)$, where $\sigma_N$ denotes the $N$-th Fej\'er mean. These are
trigonometric polynomials with $g_N(1)=0$ and $g_N'=\sigma_N(g')$, so $g_N'\to g'$ uniformly by Fej\'er's theorem. The estimate
in the proof of (i), applied to $g_N-g$, gives
\[
|\tr g_N(U_t)-\tr g(U_t)|\le\frac\pi2\,\|g_N'-g'\|_\infty\,\|U_t-I\|_1\longrightarrow0
\]
for every $t$. Moreover, $|\tr((g_N'-g')(U_\tau)\,Q_\tau)|\le\|g_N'-g'\|_\infty\tr Q_\tau$. Thus the formula for $g_N$ implies the formula for $g$.
\end{proof}

The function $\Theta$ is not continuous along a positive path, since an eigenphase which reaches $2\pi$ is counted as $0$. As a
substitute we move the cut from $1$ to a point $e^{i\beta}$ outside the spectrum. For $\beta\in(0,2\pi)$ and $U\in\cU(\HH)$ with
$U-I\in\cS_1$, $e^{i\beta}\notin\sigma(U)$ and eigenphases $(\theta_j)_j$ let
\begin{equation}\label{eq:Lambda}
\Lambda_\beta(U):=\sum_{\theta_j<\beta}\theta_j-\sum_{\theta_j>\beta}(2\pi-\theta_j) .
\end{equation}
Both series converge since $\sum_j|e^{i\theta_j}-1|<\infty$. If
$\Theta(U)<\infty$, then $\Lambda_\beta(U)=\Theta(U)-2\pi n_\beta(U)$. The next lemma states that along a positive path this windowed phase sum grows exactly at the rate
$\tr Q_t$, that no eigenphase is emitted from the point $1$ in the backward direction (part (i)), and that only finitely many eigenphases
can leave a neighbourhood of $0$ (part (ii)). It replaces the analysis of individual eigenvalue branches in \cite{TangWang}.

\begin{lemma}\label{lem:motion}
Let $U$ be a positive path on $[a,b]$.
\begin{enumerate}[label=\textup{(\roman*)}]
\item Let $\beta\in(0,2\pi)$, and let $I_0\subset[a,b]$ be an interval such that $e^{i\beta}\notin\sigma(U_t)$ for all
$t\in I_0$. Then, for all $s\le t$ in $I_0$,
\[
\Lambda_\beta(U_t)-\Lambda_\beta(U_s)=\int_s^t\tr Q_\tau\,\dd\tau\qquad\text{and}\qquad n_\beta(U_t)\le n_\beta(U_s) .
\]
\item If $U_a=I$, then $$n_\alpha(U_t)\le\frac{\pi}{2\alpha}\int_a^t\tr Q_\tau\,\dd\tau$$ for all $t\in[a,b]$ and
$\alpha\in(0,2\pi)$. In particular, $\Theta(U_t)<\infty$.
\end{enumerate}
\end{lemma}

\begin{proof}
In both parts we apply Lemma~\ref{lem:trace} to suitable real-valued functions $g\in C^1(\mathbb T)$ with $g(1)=0$, which we describe by
$\tilde g(\theta):=g(e^{i\theta})$, $\theta\in[0,2\pi]$.

(i) We may assume that $I_0$ is compact. By norm continuity there is $\eta>0$ such that no $U_t$, $t\in I_0$, has an eigenphase
in $[\beta-\eta,\beta+\eta]\subset(0,2\pi)$. First choose $g$ with $\tilde g(\theta)=\theta$ on $[0,\beta-\eta]$ and
$\tilde g(\theta)=\theta-2\pi$ on $[\beta+\eta,2\pi]$. Then $\tr g(U_t)=\Lambda_\beta(U_t)$ and $g'(U_t)=I$ for $t\in I_0$, and
Lemma~\ref{lem:trace}\,(ii) gives the first assertion. 

Next let $0<\delta<2\pi-\beta-\eta$ and choose $g$ with values in
$[0,1]$ such that $\tilde g=0$ on $[0,\beta-\eta]$, $\tilde g=1$ on $[\beta+\eta,2\pi-\delta]$, and $\tilde g$ is non-increasing
on $[2\pi-\delta,2\pi]$. Then $g'\le0$ on $[0,\beta-\eta] \cup [\beta+\eta,2\pi]$ and hence on the spectrum of $U_\tau$ for $\tau\in I_0$. Since $Q_\tau\ge0$, we have
$\tr(g'(U_\tau)Q_\tau)\le0$, and Lemma~\ref{lem:trace} yields, for $s\le t$ in $I_0$,
\[
\#\{j:\theta_j(t) \in (\beta,2\pi-\delta]\}\le\tr g(U_t)\le\tr g(U_s)\le n_\beta(U_s),
\]
where $\theta_j(t)$ denote the eigenphases of $U_t$. Letting $\delta\to0$ we obtain $n_\beta(U_t)\le n_\beta(U_s)$.

(ii) Let $0<\delta<2\pi-\alpha$ and choose $g$ with values in $[0,1]$ such that
$\tilde g(\theta)=\sin^2\bigl(\frac{\pi\theta}{2\alpha}\bigr)$ on $[0,\alpha]$, $\tilde g=1$ on $[\alpha,2\pi-\delta]$, and
$\tilde g$ is non-increasing on $[2\pi-\delta,2\pi]$. Then $g'\le\frac\pi{2\alpha}$, hence
$\tr(g'(U_\tau)Q_\tau)\le\frac\pi{2\alpha}\tr Q_\tau$. Since $g(U_a)=g(I)=0$, Lemma~\ref{lem:trace} gives
\[
\#\{j:\theta_j(t)\in (\alpha,2\pi-\delta]\}\le\tr g(U_t)\le\frac\pi{2\alpha}\int_a^t\tr Q_\tau\,\dd\tau .
\]
Letting $\delta\to0$ proves the claim.
\end{proof}

Note that the constant $\frac{\pi}{2\alpha}$ in part (ii) is not optimal, but since for proving Theorem~\ref{thm:main} it is enough to have some finite constant, we choose not to optimize it.

For a positive path $U$ on $[a,b]$ with $\Theta(U_t)<\infty$ for all $t\in[a,b]$ let us now define
\begin{align}\label{eq:mu_counter}
\mu(t):=\frac1{2\pi}\bigg(\int_a^t\tr Q_\tau\,\dd\tau-(\Theta(U_t)-\Theta(U_a))\bigg),\qquad t\in[a,b].    
\end{align}
The meaning of $\mu$ is the following. Along a positive path the eigenvalues $e^{i\theta_j(t)}$ of $U_t$ move counterclockwise
on the unit circle, and by Lemma~\ref{lem:motion}\,(i) their phases grow at the total rate $\tr Q_t$. If no eigenvalue passed
through the point $1$, we would therefore have $\Theta(U_t)-\Theta(U_a)=\int_a^t\tr Q_\tau\,\dd\tau$. An eigenphase which
reaches $2\pi$, however, ceases to be an eigenphase, and $\Theta$ drops by $2\pi$. Thus $\mu(t)$ is the number of eigenvalues
which have passed through $1$ during $(a,t]$. Proposition~\ref{prop:bookkeeping} makes this precise without following individual
eigenvalues: by (i), $\mu$ is a counting function, and by (ii), its jump at $t_0$ is the number of eigenphases which arrive at
$2\pi$ at time $t_0$. These are the eigenphases in $(\beta,2\pi)$ shortly before $t_0$, since this interval is empty at time
$t_0$ and eigenphases only move forward. In other words: $\mu$ increases by one each time an eigenphase reaches $2\pi$, and it does not change otherwise.

\begin{proposition}\label{prop:bookkeeping}
Let $U$ be a positive path on $[a,b]$ with $\Theta(U_t)<\infty$ for all $t\in[a,b]$, and let $\mu$ be defined by
\eqref{eq:mu_counter}.
\begin{enumerate}[label=\textup{(\roman*)}]
\item $\mu$ is integer-valued, non-decreasing, right-continuous and $\mu(a)=0$.
\item Let $t_0\in(a,b]$ and let $\beta\in(0,2\pi)$ be larger than all eigenphases of $U_{t_0}$. Then there is $\varepsilon>0$
such that
\[
\mu(t_0)-\mu(t)=n_\beta(U_t)\qquad\text{for all }t\in(t_0-\varepsilon,t_0).
\]
\end{enumerate}
\end{proposition}

\begin{proof}
Let $t_0\in[a,b]$. Since $\Theta(U_{t_0})<\infty$, the operator $U_{t_0}$ has only finitely many eigenphases in $[\pi,2\pi)$, so
there are $\beta\in(0,2\pi)$ larger than all its eigenphases. Let $\beta$ be any such number. Then $n_\beta(U_{t_0})=0$ and
$e^{i\beta}\notin\sigma(U_{t_0})$, and by norm continuity there is a relatively open interval $I_0\subset[a,b]$ containing $t_0$
with $e^{i\beta}\notin\sigma(U_t)$ for $t\in I_0$. By Lemma~\ref{lem:motion}\,(i), the function
$t\mapsto\int_a^t\tr Q_\tau\,\dd\tau-\Lambda_\beta(U_t)=\int_a^t\tr Q_\tau\,\dd\tau-\Theta(U_t)+2\pi n_\beta(U_t)$ is constant on
$I_0$, that is,
\begin{equation}\label{eq:mu_n}
\mu(t)+n_\beta(U_t)=\mu(t_0)\qquad\text{for all }t\in I_0 .
\end{equation}
By the same lemma, $n_\beta(U_t)$ is non-increasing on $I_0$. Hence $n_\beta(U_t)=0$ and $\mu(t)=\mu(t_0)$ for
$t\in I_0$, $t\ge t_0$, while $\mu(t)=\mu(t_0)-n_\beta(U_t)\le\mu(t_0)$ for $t\in I_0$, $t<t_0$. This proves (ii) and shows that
$\mu$ is right-continuous and non-decreasing in a neighbourhood of every point, hence on $[a,b]$. By \eqref{eq:mu_n}, the set $Z=\{t\in[a,b]:\mu(t)\in\Z\}$ is both open and closed in $[a,b]$. As $\mu(a)=0$, $Z$ cannot be the empty set, so it is all of $[a,b]$, and thus $\mu$ is integer-valued on $[a,b]$.
\end{proof}

We can now apply the previous results to the positive path that arises from Lemma~\ref{lem:curvature} for a radial family of an analytic Jordan domain. Let us explain what we mean by that.

Let $\Omega=F(\D)$ be an analytic Jordan domain. A \emph{radial family} of $\Omega$ is
\[
\gamma_r(\varphi):=F(re^{i\varphi}),\qquad\Omega_r:=F(r\D),\qquad r\in[0,1].
\]
It depends on the choice of the conformal map $F$. Every radial family is real-analytic on $[0,1]\times[0,2\pi]$ and positive, since
$J(r, \varphi)=\partial_r\gamma_r\times\partial_\varphi\gamma_r=r|F'(re^{i\varphi})|^2$. For $r\in(0,1]$ the $\Omega_r$ are analytic Jordan
domains with $\overline{\Omega_s}\subset\Omega_r$ for $s<r$, and $\gamma_0$ is constant, so that $V_{\gamma_0}=I$.

Furthermore, for a rectifiable Jordan domain $\Omega$ with $\Theta(U_\Omega)<\infty$ we write, as in Section~\ref{sec:intro_strategy},
\[
M(\Omega)=\frac{|\Omega|k^2}{4\pi}-\frac1{2\pi}\Theta(U_\Omega)
\]
for the right-hand side of \eqref{eq:main} with $\lambda=k^2$. 

\begin{corollary}\label{cor:analytic}
Let $\Omega$ be an analytic Jordan domain with a radial family $(\Omega_r)_{r\in[0,1]}$. Then $U_\Omega-I\in\cS_1$ and
$n_\alpha(U_\Omega)\le\frac{\pi k^2|\Omega|}{4\alpha}$ for all $\alpha\in(0,2\pi)$. Moreover, $M(\Omega)$ is a non-negative integer, $r\mapsto M(\Omega_r)$ is non-decreasing on $(0,1]$, and $M(\Omega_r)=0$ for all sufficiently small $r>0$.
\end{corollary}

\begin{proof}
We apply Lemma~\ref{lem:curvature} to the radial family with $R_0=I$. Then $U_0=I$ and the path $r\mapsto U_r$ is positive.
By Lemma~\ref{lem:curvature}~(ii), and since $|F'|^2$ is the Jacobian of $F$,
$$\int_0^r\tr Q_\tau\,\dd\tau=\frac{k^2}2\int_0^r\!\!\int_0^{2\pi}\rho\,|F'(\rho e^{i\varphi})|^2\,\dd\varphi\,\dd\rho=\frac{k^2}2|\Omega_r|.$$
Since $F$ is conformal on an open neighbourhood of $\overline{\D}$, the function $z\mapsto F(z)-F(0)$ has exactly one zero in $r\D$ for $r\in(0,1]$, and this zero is simple. By the argument principle,
$\gamma_r$ has winding number $1$ around $F(0)\in\Omega_r$. Hence $\gamma_r$ is a positively oriented parametrization of
$\partial\Omega_r$, and $U_r$ is unitarily equivalent to $U_{\Omega_r}$.
The first two assertions follow from \eqref{eq:tracebound} and Lemma~\ref{lem:motion}\,(ii) with $r=1$. Furthermore, since $U_0=I$, we have $\Theta(U_0)=0$, hence
$$M(\Omega_r)=\frac1{2\pi}\bigg(\int_0^r\tr Q_\tau\,\dd\tau-(\Theta(U_r)-\Theta(U_0))\bigg)=\mu(r)$$
with $\mu(r)$ from \eqref{eq:mu_counter}. Proposition~\ref{prop:bookkeeping} says that $\mu$ is integer-valued and non-decreasing with $\mu(0)=0$. Finally, since $\Theta(U_r) \geq 0$, $\mu(r)=M(\Omega_r)\le\frac{|\Omega_r|k^2}{4\pi}<1$ for small $r$, so, as $\mu$ is integer-valued, $M(\Omega_r)=\mu(r)=0$ for small $r$. This finishes the proof.
\end{proof}

The trace class property and the finiteness of the number of eigenphases in $(\pi,2\pi)$ are contained in
\cite[Proposition~3.2 and Lemma~6.2]{TangWang}. The proof we gave here is different. It neither uses the analyticity of the family $\gamma_r$ nor tracks individual eigenvalue
branches. Instead, it works directly with traces.

We end the section with a stability lemma for eigenphases, which will be needed in Section~\ref{sec:proof} when the exact Weyl formula is extended from analytic Jordan domains to general rectifiable Jordan domains.

\begin{lemma}\label{lem:stability}
Let $U_n,U\in\cU(\HH)$ with $U_n-I$, $U-I$ compact and $\|U_n-U\|\to0$ as $n\to \infty$.
\begin{enumerate}[label=\textup{(\roman*)}]
\item If $0<\alpha<\beta<2\pi$ and $e^{i\alpha},e^{i\beta}\notin\sigma(U)$, then for all sufficiently large $n$ the operators
$U_n$ and $U$ have the same number of eigenphases in $(\alpha,\beta)$.
\item $n_\alpha(U)\le\liminf_{n\to\infty}n_\alpha(U_n)$ for every $\alpha\in(0,2\pi)$.
\item If, in addition, $\tilde U_n,\tilde U\in\cU(\HH)$ with $\tilde U_n-I$, $\tilde U-I$ compact, $\|\tilde U_n-\tilde U\|\to0$ as $n\to \infty$,
and $\tilde U_n$ is unitarily equivalent to $U_n$ for every $n$, then $U$ and $\tilde U$ have the same eigenphases, including
multiplicities.
\end{enumerate}
\end{lemma}

\begin{proof}
(i) Let $\Gamma$ be the positively oriented boundary of $\{\rho e^{i\theta}:\rho \in (\frac{1}{2},2),\ \theta\in(\alpha,\beta)\}$. It
meets the unit circle only in $e^{i\alpha}$ and $e^{i\beta}$ and hence lies in the resolvent set of $U$. The Riesz projection
$P=\frac1{2\pi i}\oint_\Gamma(z-U)^{-1}\dd z$ is the spectral projection of $U$ for the arc $\{e^{i\theta}:\alpha<\theta<\beta\}$,
and its rank is the number of eigenphases of $U$ in $(\alpha,\beta)$. For large $n$, $\Gamma$ lies in the resolvent set of $U_n$
and the corresponding projections $P_n=\frac1{2\pi i}\oint_\Gamma(z-U_n)^{-1}\dd z\to P$ in norm as $n\to \infty$. Orthogonal projections at distance less than one have the same
rank \cite[Chapter~I, \S4.6]{Kato}, thus $U_n$ and $U$ have the same number of eigenphases in $(\alpha,\beta)$.

(ii) If $n_\alpha(U)\ge N$ for some $N\in\N$, we choose $\alpha',\beta' \in (\alpha,2\pi)$, $\alpha'<\beta'$, with $e^{i\alpha'},e^{i\beta'}\notin\sigma(U)$
such that $U$ has at least $N$ eigenphases in $(\alpha',\beta')$. By (i), $n_\alpha(U_n)\ge N$ for all large $n$.

(iii) Let $0<\alpha<\beta<2\pi$ be such that $e^{i\alpha}$ and $e^{i\beta}$ belong neither to $\sigma(U)$ nor to
$\sigma(\tilde U)$. By (i), applied to both sequences $U_n$ and $\tilde U_n$, for large $n$ the operators $U_n$ and $U$ have the same number of
eigenphases in $(\alpha,\beta)$, and so do $\tilde U_n$ and $\tilde U$. As $U_n$ and $\tilde U_n$ are unitarily equivalent, it
follows that $U$ and $\tilde U$ have the same number of eigenphases in $(\alpha,\beta)$. Now let $\theta_0\in(0,2\pi)$. Since
the eigenphases of $U$ and $\tilde U$ can accumulate only at $0$ and at $2\pi$, there are $\alpha<\theta_0<\beta$ as above such
that $(\alpha,\beta)$ contains no eigenphase of $U$ or $\tilde U$ different from $\theta_0$. Hence $e^{i\theta_0}$ has the same
multiplicity as an eigenvalue of $U$ and of $\tilde U$.
\end{proof}

\section{Linking eigenphases and Dirichlet eigenvalues}\label{sec:analytic}

The following proposition is the place where the monodromy is connected to the Dirichlet problem.

\begin{proposition}\label{prop:TW}
Let $\Omega$ be an analytic Jordan domain with a radial family $(\Omega_r)_{r\in[0,1]}$, and assume that $k^2$ is an eigenvalue of
$-\Delta_\Omega$ of multiplicity $m\ge1$. Then for every $\alpha\in(0,2\pi)$ there is $r_\alpha<1$ such that
\[
n_\alpha(U_{\Omega_r})\ge m\qquad\text{for all }r\in(r_\alpha,1).
\]
\end{proposition}

It is \cite[Proposition~5.3]{TangWang}, where it
is stated for $\alpha\in(\pi,2\pi)$. The proof given there relates $U_{\Omega_r}$ to the Dirichlet-to-Neumann map of $\Omega_r$
by means of a Cayley transform and uses that the Dirichlet-to-Neumann form diverges to $-\infty$ on an $m$-dimensional space
when a Dirichlet eigenvalue of multiplicity $m$ is approached from smaller domains. We give below a proof that avoids the Dirichlet-to-Neumann map and uses directly the properties of normalized derivative sequences of Herglotz wave functions.

Let
$\sigma$ denote the normalized arc length measure on the unit circle $\mathbb T$, and let $L^2(\mathbb T):=L^2(\mathbb T,\sigma)$.
For $g\in L^2(\mathbb T)$ and $z\in\C$ we put
\begin{equation}\label{eq:herglotz}
u_g(z):=\int_{\mathbb T}g(\omega) p_z(\omega)\,\dd\sigma(\omega),\qquad p_z(\omega):=e^{-ik\operatorname{Re}(z\overline\omega)},
\end{equation}
and
\begin{equation}\label{eq:jet}
y_g(z):=\bigg(\int_{\mathbb T}g(\omega)\,\overline\omega^{\,n+1} p_z(\omega)\,\dd\sigma(\omega)\bigg)_{n\in\N_0} .
\end{equation}
The function $u_g$ is an entire solution of $-\Delta u=k^2u$, a \emph{Herglotz wave function} with density $g$. Herglotz wave functions are superpositions of plane waves $p_z(\omega)$. Since
$\partial_z p_z(\omega)=-\frac{ik}2 \overline\omega p_z(\omega)$, the components of $y_g(z)$ are the normalized derivatives
$(2i/k)^{n+1}\partial^{n+1}u_g(z)$ considered in Section~\ref{sec:intro_main}. In particular,
\begin{equation}\label{eq:jet0}
(y_g(z))_0=\frac{2i}k\,\partial u_g(z).
\end{equation}
On the other hand, the numbers $(y_g(z))_n$ are the Fourier coefficients with indices $n+1$, $n\in\N_0$, of the function $g p_z\in L^2(\mathbb T)$ where
$|p_z|=1$. Hence $y_g(z)\in\HH$ and $\|y_g(z)\|\le\|g\|_{L^2(\mathbb T)}$ by Bessel's inequality. Thus Herglotz wave functions have square summable
sequences of normalized derivatives \cite{TangWang}. In general, this is not the case for Dirichlet eigenfunctions.

\begin{lemma}[Herglotz wave functions along a closed curve]\label{lem:herglotz}
Let $\gamma$ be a closed curve, let $g\in L^2(\mathbb T)$, and put $y(\varphi):=y_g(\gamma(\varphi))$ and
$h(\varphi):=u_g(\gamma(\varphi))$ for $\varphi\in[0,2\pi]$.
\begin{enumerate}[label=\textup{(\roman*)}]
\item For all $\varphi\in[0,2\pi]$,
\begin{align}\label{eq:y_integraleq}
  y(\varphi)=y(0)+\int_0^\varphi\Bigl(\cA(\gamma'(s))y(s)-\frac{ik}2\,\overline{\gamma'(s)} h(s) e_0\Bigr)\dd s .  
\end{align}
\item $\displaystyle(V_\gamma^*-I)\,y(0)=-\frac{ik}2\int_0^{2\pi}\overline{\gamma'(s)} h(s) W_\gamma(s)^*e_0\,\dd s$.
\item Assume in addition that $\gamma$ is a positively oriented regular $C^1$ parametrization of a Jordan curve, and let $G$ be
the interior of this curve. Then
\[
\langle y(0),(V_\gamma^*-I)\,y(0)\rangle
=\frac i2\int_G(|\nabla u_g|^2-k^2|u_g|^2)\,\dd x-\frac12\int_0^{2\pi}h\overline{h'}\,\dd\varphi+\rho
\]
with a number $\rho\in\C$ which satisfies $|\rho|\le\frac{k^2}8\bigl(\int_0^{2\pi}|\gamma'|\,|h|\,\dd\varphi\bigr)^2$.
\end{enumerate}
\end{lemma}

Parts (i) and (ii) are \cite[(2.6) and (2.10)]{TangWang} and capture the fact that the sequence of normalized derivatives of a Herglotz wave
function solves the transport equation up to a term which is proportional to its boundary values, and if these are small, then $y(0)$ is almost fixed by the monodromy. Part (iii) shows that in this case the side from which the corresponding eigenvalues approach $1$ is determined by the sign of the energy $\int_G(|\nabla u_g|^2-k^2|u_g|^2)\,\dd x$. 

\begin{proof}
(i) Fix $\omega\in\mathbb T$. The function $\varphi\mapsto\operatorname{Re}(\gamma(\varphi)\overline\omega)$ is absolutely
continuous with derivative $\operatorname{Re}(\gamma'\overline\omega)=\frac12(\gamma'\overline\omega+\overline{\gamma'}\omega)$
almost everywhere. Hence $\varphi\mapsto p_{\gamma(\varphi)}(\omega)=e^{-ik\operatorname{Re}(\gamma(\varphi)\overline\omega)}$ is
absolutely continuous as well, and by the fundamental theorem of calculus
\[
p_{\gamma(\varphi)}(\omega)=p_{\gamma(0)}(\omega)-\frac{ik}2\int_0^\varphi\bigl(\gamma'(s)\,\overline\omega+\overline{\gamma'(s)}\,\omega\bigr)\,p_{\gamma(s)}(\omega)\,\dd s .
\]
We multiply by $g(\omega)\,\overline\omega^{\,n+1}$ and integrate over $\mathbb T$. The integrand on the right-hand side is
bounded by $k\,|\gamma'(s)|\,|g(\omega)|$, which is integrable over $[0,2\pi]\times\mathbb T$, so the order of integration may
be interchanged by Fubini's theorem. Writing $y=(y_n)_{n\in\N_0}$, we obtain
\begin{align*}
    y_0(\varphi)&=y_0(0)-\frac{ik}2\int_0^\varphi(\gamma'y_1+\overline{\gamma'}h)\,\dd s, \\
    y_n(\varphi)&=y_n(0)-\frac{ik}2\int_0^\varphi(\gamma'y_{n+1}+\overline{\gamma'}y_{n-1})\,\dd s, \qquad n\geq 1.
\end{align*}
Since $|p_z-p_{z'}|\le k|z-z'|$ on $\mathbb T$ for $z,z'\in\C$, Bessel's inequality gives
$\|y(\varphi)-y(\psi)\|\le \Vert g (p_{\gamma(\varphi)}-p_{\gamma(\psi)}) \Vert_{L^2(\mathbb{T})} \leq  k\,|\gamma(\varphi)-\gamma(\psi)|\,\|g\|_{L^2(\mathbb T)}$. Hence $y$ is continuous with values in
$\HH$, and the integrand in \eqref{eq:y_integraleq} is integrable with values in $\HH$. By \eqref{eq:cA}, the identities above
are the components of \eqref{eq:y_integraleq}. This proves (i).

(ii) Let
\begin{equation}\label{eq:duhamel}
\tilde y(\varphi):=W_\gamma(\varphi)\Bigl(y(0)-\frac{ik}2\int_0^\varphi\overline{\gamma'(s)}\,h(s)\,W_\gamma(s)^*e_0\,\dd s\Bigr).
\end{equation}
We claim that $\tilde y$ satisfies the integral equation \eqref{eq:y_integraleq} in (i) and that by uniqueness $\tilde y=y$. To show that let us abbreviate $W=W_\gamma$ and write $\tilde y=Wc$, where
$c(\varphi)$ denotes the expression in brackets in \eqref{eq:duhamel}. The integrand in \eqref{eq:duhamel} is measurable with
norm at most $\frac k2|\gamma'|\,|h|\in L^1(0,2\pi)$, so $c$ is absolutely continuous with $c(0)=y(0)$ and
$c'=-\frac{ik}2\,\overline{\gamma'}\,h\,W^*e_0$ almost everywhere. By Lemma~\ref{lem:transport}\,(i), $W$ is absolutely continuous
with $W'=\cA(\gamma')W$ almost everywhere, and $W(\varphi)$ is unitary. Hence $\tilde y$ is absolutely continuous with
$\tilde y(0)=y(0)$ and, almost everywhere,
\[
\tilde y'=W'c+Wc'=\cA(\gamma')\,Wc-\frac{ik}2\,\overline{\gamma'}\,h\,WW^*e_0=\cA(\gamma')\,\tilde y-\frac{ik}2\,\overline{\gamma'}\,h\,e_0 .
\]
Integrating from $0$ to $\varphi$ gives \eqref{eq:y_integraleq} for $\tilde y$. Furthermore, equation \eqref{eq:y_integraleq} has only one continuous solution with a given initial value. Indeed, the difference $d=\tilde y - y$ of two solutions satisfies $d(\varphi)=\int_0^\varphi\cA(\gamma'(s))\,d(s)\,\dd s$, because the term containing $h$ cancels. Hence $d$ is
absolutely continuous with $d(0)=0$ and $d'=\cA(\gamma')\,d$ almost everywhere. Since $\cA(\gamma')$ is skew-adjoint,
$(\|d\|^2)'=2\operatorname{Re}\langle d,\cA(\gamma')\,d\rangle=0$, and thus $d=0$ and therefore $\tilde y=y$. Finally, because $\gamma$ is closed, $y(2\pi)=y(0)$, and because $W_\gamma(2\pi)=V_\gamma$ is unitary, applying $V_\gamma^*$ to both sides of
\eqref{eq:duhamel} at $\varphi=2\pi$ and subtracting $y(0)$ gives (ii).

(iii) By (ii),
$$\langle y(0),(V_\gamma^*-I)y(0)\rangle=-\frac{ik}2\int_0^{2\pi}\overline{\gamma'(s)}h(s)\langle W_\gamma(s)y(0),e_0\rangle\,\dd s,$$
and by \eqref{eq:duhamel} with $\tilde y=y$,
\[
W_\gamma(s)y(0)=y(s)+\frac{ik}2\int_0^s\overline{\gamma'(t)} h(t) W_\gamma(s)W_\gamma(t)^*e_0\,\dd t .
\]
Since $\langle y(s),e_0\rangle=\overline{y_0(s)}=-\frac{2i}k\,\overline{\partial u_g(\gamma(s))}$ by \eqref{eq:jet0}, we obtain
\[
\langle y(0),(V_\gamma^*-I)y(0)\rangle=-\int_0^{2\pi}h \, \overline{\partial u_g(\gamma)\gamma'}\,\dd s+\rho
\]
with
\[
\rho=-\frac{k^2}4\int_0^{2\pi}\!\!\int_0^s\overline{\gamma'(s)}\,h(s)\,\gamma'(t)\,\overline{h(t)}\,
\langle W_\gamma(s)W_\gamma(t)^*e_0,e_0\rangle\,\dd t\,\dd s .
\]
Since $W_\gamma(s)$ and $W_\gamma(t)$ are unitary and $\|e_0\|=1$, the inner product in the last integral has modulus at most
$1$. With $f:=|\gamma'|\,|h|$ this gives
\[
|\rho|\le\frac{k^2}4\int_0^{2\pi}\!\!\int_0^sf(s)\,f(t)\,\dd t\,\dd s=\frac{k^2}8\bigg(\int_0^{2\pi}f(s)\,\dd s\bigg)^2 ,
\]
because $f(s)f(t)$ is symmetric in $s$ and $t$, so that its integral over the triangle $\{t<s\}$ is half of its integral over
$[0,2\pi]^2$.

Let $\nu=-i\gamma'/|\gamma'|$
be the outer unit normal of $G$, and let $\bar\partial=\frac12(\partial_{x_1}+i\partial_{x_2})$. Since $h'=(u_g \circ \gamma)'=(\partial u_g\circ\gamma )\gamma'+(\bar\partial u_g \circ\gamma) \overline{\gamma'}$ and
$|\gamma'|(\partial_\nu u_g \circ \gamma)=-i(\partial u_g \circ \gamma)\gamma'+i(\bar\partial u_g \circ\gamma)\overline{\gamma'}$, we have
$2(\partial u_g \circ\gamma)\gamma'=h'+i|\gamma'|(\partial_\nu u_g \circ\gamma)$. Hence
\begin{align*}
 -\int_0^{2\pi}h\;\overline{\partial u_g(\gamma)\,\gamma'}\,\dd s
&=-\frac12\int_0^{2\pi}h\,\overline{h'}\,\dd s+\frac i2\int_{0}^{2\pi} h\,\overline{(\partial_\nu u_g \circ\gamma)} |\gamma'|\,\dd s  \\
&=-\frac12\int_0^{2\pi}h\,\overline{h'}\,\dd s+\frac i2\int_{\partial G}u_g\,\overline{\partial_\nu u_g}\,|\dd z| , 
\end{align*}
and by Green's formula the last integral equals $\int_G(|\nabla u_g|^2-k^2|u_g|^2)\,\dd x$.
\end{proof}

In general, Dirichlet eigenfunctions are not Herglotz wave functions, but they can be approximated by them.

\begin{lemma}\label{lem:runge}
Let $\Omega$ be an analytic Jordan domain, let $u\in C^\infty(\Omega)$ satisfy $-\Delta u=k^2u$ in $\Omega$, and let
$K\subset\Omega$ be compact. Then for every $\varepsilon>0$ there is $g\in L^2(\mathbb T)$ such that
$|u_g-u|+|\nabla(u_g-u)|\le\varepsilon$ on $K$.
\end{lemma}

\begin{proof}
The set $\C\setminus\overline\Omega$ is connected. By \cite[Theorem~1]{Weck}, the Herglotz wave functions are therefore dense
in the space of all solutions of $-\Delta w=k^2w$ in $\Omega$ with respect to uniform convergence of all derivatives on compact
subsets of $\Omega$. Here the Herglotz wave functions of \cite{Weck} coincide with ours after the substitution $p=-k\omega$.
In particular, there is $g\in L^2(\mathbb T)$ with $|u_g-u|+|\nabla(u_g-u)|\le\varepsilon$ on $K$.
\end{proof}

We now proceed to prove Proposition~\ref{prop:TW}. The idea is to use the $m$-dimensional space of Dirichlet eigenfunctions to the eigenvalue $k^2$ of $-\Delta_\Omega$, restrict the eigenfunctions to $\Omega_r$ for $r$ close to $1$ and approximate these restrictions with Herglotz waves $u_g$. The energy $\int_G(|\nabla u_g|^2-k^2|u_g|^2)\,\dd x$ of these Herglotz waves has negative sign which implies with Lemma \ref{lem:herglotz}~(iii) that there are eigenphases of $U_{\Omega_r}$ that approach $1$ from below.

\begin{proof}[Proof of Proposition~\ref{prop:TW}]
\emph{Step 1: A criterion.} Let $U\in\cU(\HH)$ with $U-I$ compact, and let $\alpha\in(0,2\pi)$. We claim that
$n_\alpha(U)\ge m$ if there is an $m$-dimensional subspace $E\subset\HH$ such that
\begin{equation}\label{eq:criterion}
\operatorname{Re}\bigl(e^{-i\alpha/2}\,\langle v,(U-I)v\rangle\bigr)<0\qquad\text{for all }v\in E\setminus\{0\}.
\end{equation}
Indeed, the left-hand side is equal to $\langle v,Lv\rangle$ with the compact self-adjoint operator
$$L:=\frac12\bigl(e^{-i\alpha/2}(U-I)+e^{i\alpha/2}(U^*-I)\bigr),$$
where $L$ is diagonal in an eigenbasis of $U$. The eigenvalues of $L$ are $0$ and
\begin{align*}
    \frac12\bigl(e^{-i\alpha/2}(e^{i\theta_j}-1)+e^{i\alpha/2}(e^{-i\theta_j}-1)\bigr)=\cos\bigg(\theta_j-\frac\alpha2\bigg)-\cos\frac\alpha2,
\end{align*}
 where $\theta_j$ are the eigenphases of $U$. The latter are negative if and only if
$\theta_j\in(\alpha,2\pi)$. If $n_\alpha(U)<m$, then any $m$-dimensional subspace $E \subset \HH$ contains a non-zero vector $v$ which is orthogonal to all eigenvectors
of $U$ with eigenphases in $(\alpha,2\pi)$, and $\langle v,Lv\rangle\ge0$ for this vector, in contradiction to
\eqref{eq:criterion}.

\emph{Step 2: Eigenfunctions near the boundary.} Let $\Omega=F(\D)$, where $F$ is the conformal map which defines the given radial family, and let $E_\Omega=\ker(-\Delta_\Omega-k^2)$ be the eigenspace to the eigenvalue $k^2$, a complex vector space of dimension $m$. We choose an orthonormal basis $u_1,\dots,u_m$ of $E_\Omega$ in $L^2(\Omega)$. Since $\partial\Omega$ is analytic,
$E_\Omega\subset C^\infty(\overline\Omega)$. For
$u\in E_\Omega$ let $\tilde u=u\circ F\in C^\infty(\overline\D)$ be the eigenfunction pulled back to the disk. In the following, $C$ denotes constants which depend only on
$F$, $k$ and the chosen basis of $E_\Omega$. 

If $u=\sum_ic_iu_i$, then $\sum_i|c_i|\le \sqrt{m} (\sum_i|c_i|^2)^{1/2} =\sqrt m\,\|u\|_{L^2(\Omega)}$. Hence $\tilde u$ and its
derivatives up to second order are bounded by $C\|u\|_{L^2(\Omega)}$ on $\overline\D$, and
$|u|+|\nabla u|\le C\|u\|_{L^2(\Omega)}$ on $\overline\Omega$. Since $u=0$ on $\partial\Omega$, the functions $\tilde u(re^{i\varphi})$ and $\partial_\varphi(\tilde u(re^{i\varphi}))$
vanish for $r=1$, and their derivatives with respect to $r$ are bounded by $C\|u\|_{L^2(\Omega)}$. Integrating from $r$ to $1$
and using $u(\gamma_r(\varphi))=\tilde u(re^{i\varphi})$, we obtain, for $r\in[0,1]$ and $u\in E_\Omega$,
\begin{equation}\label{eq:collar1}
|u(\gamma_r(\varphi))|+|\partial_\varphi(u(\gamma_r(\varphi)))|\le C (1-r)\|u\|_{L^2(\Omega)},
\qquad\varphi\in[0,2\pi].
\end{equation}
Moreover, there are $c>0$ and $r_0\in[\frac12,1)$ such that
\begin{equation}\label{eq:collar2}
q_r(u):=\int_{\Omega_r}\bigl(|\nabla u|^2-k^2|u|^2\bigr)\,\dd x\le-c\,(1-r)\,\|u\|_{L^2(\Omega)}^2,\qquad r\in[r_0,1),\ u\in E_\Omega .
\end{equation}
To see this, we use the conformal invariance of the Dirichlet integral and polar coordinates in $\D$, which give
\[
q_r(u)=\int_0^r\!\!\int_0^{2\pi}\bigl(|\nabla\tilde u|^2-k^2|F'|^2|\tilde u|^2\bigr)(\rho e^{i\varphi})\,\rho\,\dd\varphi\,\dd\rho .
\]
Hence $r\mapsto q_r(u)$ is continuously differentiable with
$\partial_rq_r(u)=r\int_0^{2\pi}\Psi(re^{i\varphi})\,\dd\varphi$, where $\Psi:=|\nabla\tilde u|^2-k^2|F'|^2|\tilde u|^2$. Since
$\tilde u$ vanishes on $\mathbb T$, the derivative at $r=1$ is $b(u):=\int_0^{2\pi}|\nabla\tilde u(e^{i\varphi})|^2\,\dd\varphi$.
By the bounds on $\tilde u$ and its derivatives, $|\Psi|+|\nabla\Psi|\le C\|u\|_{L^2(\Omega)}^2$ on $\overline\D$, and therefore
\begin{align*}
 |\partial_rq_r(u)-b(u)|\le(1-r)\int_0^{2\pi}|\Psi(re^{i\varphi})|\,\dd\varphi
+\int_0^{2\pi}\bigl|\Psi(re^{i\varphi})-\Psi(e^{i\varphi})\bigr|\,\dd\varphi\le C(1-r)\|u\|_{L^2(\Omega)}^2 .   
\end{align*}
Moreover, $q_1(u)=0$ since $u$ is an eigenfunction. Therefore
\[
q_r(u)=-\int_r^1\partial_\rho q_\rho(u)\,\dd\rho\le-(1-r)\,b(u)+C(1-r)^2\|u\|_{L^2(\Omega)}^2 .
\]
If $b(u)=0$, then $u$ and $\nabla u$ vanish on $\partial\Omega$, and $u=0$ by unique continuation. Hence $b$ is a positive
definite Hermitian form on the finite-dimensional space $E_\Omega$, so that $b(u)\ge b_0\|u\|_{L^2(\Omega)}^2$ with some
$b_0>0$, and \eqref{eq:collar2} follows.

\emph{Step 3: Approximation by Herglotz waves and conclusion.} Fix $r\in[r_0,1)$. By Lemma~\ref{lem:runge} there are densities
$g_1,\dots,g_m\in L^2(\mathbb T)$ such that $|u_{g_i}-u_i|+|\nabla(u_{g_i}-u_i)|\le(1-r)^2$ on $\overline{\Omega_r}$. For
$u=\sum_ic_iu_i\in E_\Omega$ let $g_u:=\sum_ic_ig_i$ and $v_u:=y_{g_u}(\gamma_r(0))\in\HH$. The maps $u\mapsto g_u$ and
$u\mapsto v_u$ are linear, and since $\sum_i|c_i|\le\sqrt m\,\|u\|_{L^2(\Omega)}$,
\begin{equation}\label{eq:delta}
|u_{g_u}-u|+|\nabla(u_{g_u}-u)|\le C\,(1-r)^2\,\|u\|_{L^2(\Omega)}\qquad\text{on }\overline{\Omega_r} .
\end{equation}
We apply Lemma~\ref{lem:herglotz}\,(iii) to the curve $\gamma_r$, whose interior is $\Omega_r$, and to the density $g_u$. By
\eqref{eq:collar2} and \eqref{eq:delta},
\[
\int_{\Omega_r}\bigl(|\nabla u_{g_u}|^2-k^2|u_{g_u}|^2\bigr)\,\dd x\le-c\,(1-r)\,\|u\|_{L^2(\Omega)}^2+C(1-r)^2\|u\|_{L^2(\Omega)}^2 ,
\]
and by \eqref{eq:collar1} and \eqref{eq:delta}, the function $h=u_{g_u}\circ\gamma_r$ satisfies
$|h|+|h'|\le C(1-r)\|u\|_{L^2(\Omega)}$, so that the second and the third term on the right-hand side of
Lemma~\ref{lem:herglotz}\,(iii) are bounded by $C(1-r)^2\|u\|_{L^2(\Omega)}^2$. Since
$\operatorname{Re}(ie^{-i\alpha/2})=\sin\frac\alpha2>0$ for $\alpha\in(0,2\pi)$, we obtain
\[
\operatorname{Re}\Bigl(e^{-i\alpha/2}\bigl\langle v_u,(V_{\gamma_r}^*-I)\,v_u\bigr\rangle\Bigr)
\le-\Bigl(\frac c2\sin\frac\alpha2-C(1-r)\Bigr)(1-r)\,\|u\|_{L^2(\Omega)}^2 ,\qquad u\in E_\Omega .
\]
The right-hand side is negative for $u\ne0$ if $r$ is sufficiently close to $1$. In particular, $v_u\ne0$ for $u\ne0$, so that
$\{v_u:u\in E_\Omega\}$ is an $m$-dimensional subspace of $\HH$ on which \eqref{eq:criterion} holds for $U=V_{\gamma_r}^*$.
The operator $V_{\gamma_r}^*$ is unitarily equivalent to $U_{\Omega_r}$, and $V_{\gamma_r}^*-I$ is compact by
Corollary~\ref{cor:analytic}. Hence Step~1 applies and gives $n_\alpha(U_{\Omega_r})=n_\alpha(V_{\gamma_r}^*)\ge m$.
\end{proof}

\section{A monotonicity principle for eigenphases}\label{sec:monotonicity}

For a bounded domain $\Omega$ we abbreviate from now on
\[
N(\Omega):=N_\Omega(k^2),\qquad m(\Omega):=\dim\ker(-\Delta_\Omega-k^2).
\]
We conclude in this section from Proposition~\ref{prop:bookkeeping}, Corollary~\ref{cor:analytic} and Proposition~\ref{prop:TW} the following monotonicity principle for $M(\Omega)$.

\begin{proposition}\label{prop:nested}
Let $\Omega$ and $\Omega'$ be analytic Jordan domains with $\overline\Omega\subset\Omega'$. Then
\[
M(\Omega)\le M(\Omega')-m(\Omega').
\]
In particular, $M(\Omega)\le M(\Omega')$.
\end{proposition}

\begin{proof}
\emph{Step 1: $M(\Omega)\le M(\Omega')$.} The set $G:=\Omega'\setminus\overline\Omega$ is a doubly connected domain whose boundary
consists of the two disjoint regular analytic Jordan curves $\partial\Omega$ and $\partial\Omega'$. Hence there are $\rho\in(0,1)$
and a conformal map $\Phi$ from the annulus $\{\rho<|w|<1\}$ onto $G$ \cite[Chapter~6, Theorem~10]{Ahlfors}. Since $\Phi$ is a
homeomorphism, each of the two boundary circles corresponds to one of the two boundary curves, and replacing $\Phi(w)$ by
$\Phi(\rho/w)$ if necessary, we may assume that $\Phi(w)$ approaches $\partial\Omega$ as $|w|\to\rho$ and $\partial\Omega'$ as
$|w|\to1$.

We claim that $\Phi$ extends to a holomorphic and injective map in a neighbourhood of the closed annulus, which maps the circles
$|w|=\rho$ and $|w|=1$ onto $\partial\Omega$ and $\partial\Omega'$, respectively. To prove this, let $F_0$ and $F_1$ be
holomorphic and injective in a neighbourhood of $\overline\D$ with $F_0(\D)=\Omega$ and $F_1(\D)=\Omega'$. The function
$H_1:=F_1^{-1}\circ\Phi$ satisfies the assumptions of Lemma~\ref{lem:reflection} with $r_0=\rho$. By this lemma, $H_1$ extends
to a holomorphic and injective function in a neighbourhood of the circle $|w|=1$, and $F_1\circ H_1$ extends $\Phi$ there.
Similarly, for $r_0<1$ sufficiently close to $1$, the function $H_0(w):=1/F_0^{-1}(\Phi(\rho/w))$, $r_0<|w|<1$, satisfies the
assumptions of Lemma~\ref{lem:reflection}, and $w\mapsto F_0(1/H_0(\rho/w))$ extends $\Phi$ to a neighbourhood of the circle
$|w|=\rho$. By Lemma~\ref{lem:reflection}, the extended map sends the circles $|w|=1$ and $|w|=\rho$ onto
$F_1(\mathbb T)=\partial\Omega'$ and $F_0(\mathbb T)=\partial\Omega$, respectively. It is injective, because it maps the open
annulus onto $G$, points with $|w|\ge1$ into $\C\setminus\Omega'$ and points with $|w|\le\rho$ into $\overline\Omega$, and it is
injective on each of these three sets. This proves the claim.

Let then
\[
\gamma_t(\varphi):=\Phi(te^{i\varphi}),\qquad t\in[\rho,1].
\]
Each $\gamma_t$ is a regular analytic Jordan curve. Let $\Omega_t$ be its interior. By the Jordan curve theorem,
$\Omega_t=\Omega\cup\Phi(\{\rho\le|w|<t\})$. In particular, $\Omega_\rho=\Omega$, $\Omega_1=\Omega'$, and
$\overline{\Omega_s}\subset\Omega_t$ for $s<t$.

The curves $\gamma_t$ are positively oriented. Indeed, let $\rho<r<|w_0|<t\le1$ and $c:=\Phi(w_0)$. Since $\Phi$ is injective,
$\Phi-c$ has exactly one zero in $\{r<|w|<t\}$, and this zero is simple. By the argument principle, the winding number of
$\gamma_t$ around $c$ exceeds the winding number of $\gamma_r$ around $c$ by $1$. The latter is zero, because $c$ lies in the
exterior of $\gamma_r$. As $c$ lies in the interior of $\gamma_t$, this shows that $\gamma_t$ is positively oriented for
$t\in(\rho,1]$.
The winding number of $\gamma_t$ around a point of $\Omega$ does not depend on $t\in[\rho,1]$, since the curves do not pass
through this point. Hence $\gamma_\rho$ is positively oriented as well.

Moreover, we have $J(t, \varphi)=t|\Phi'(te^{i\varphi})|^2>0$. By Lemma~\ref{lem:curvature} and Corollary~\ref{cor:analytic}
(applied to $\Omega_\rho=\Omega$) we obtain a positive path $U_t$ on $[\rho,1]$ for which each $U_t$ is unitarily equivalent to
$U_{\Omega_t}$, since $U_t = R_t^*V_t^* R_t$ and $U_{\Omega_t}=V_t^*$. By Lemma~\ref{lem:curvature}~(ii), and since $|\Phi'|^2$
is the Jacobian of $\Phi$,
$$\int_\rho^t\tr Q_\tau\,\dd\tau=\frac{k^2}2\int_\rho^t\!\!\int_0^{2\pi}\tau\,|\Phi'(\tau e^{i\varphi})|^2\,\dd\varphi\,\dd\tau
=\frac{k^2}2\,|\Phi(\{\rho<|w|<t\})|=\frac{k^2}2\bigl(|\Omega_t|-|\Omega|\bigr).$$
By Corollary~\ref{cor:analytic}, applied to each $\Omega_t$, we have $\Theta(U_t)<\infty$ for all $t$. Hence the function $\mu$ of
Proposition~\ref{prop:bookkeeping} is $\mu(t)=M(\Omega_t)-M(\Omega)$, and it is non-decreasing. Thus
$$M(\Omega')-M(\Omega)=\mu(1)\ge \mu(\rho) = 0.$$

\emph{Step 2: $M(\Omega)\le  M(\Omega')-m(\Omega')$.} We may assume $m:=m(\Omega')\ge1$. Let $(\Omega'_r)_{r\in[0,1]}$ be a radial family of $\Omega'$ and $U_r$ the
corresponding positive path from the proof of Corollary~\ref{cor:analytic}, for which $\mu(r)=M(\Omega'_r)$. We choose
$\beta\in(\pi,2\pi)$ larger than all eigenphases of $U_{\Omega'}$. By Proposition~\ref{prop:bookkeeping}\,(ii) with $t_0=1$ and by
Proposition~\ref{prop:TW} with $\alpha=\beta$,
\[
M(\Omega')-M(\Omega'_r)=n_\beta(U_{\Omega'_r})\ge m\qquad\text{for all }r<1\text{ sufficiently close to }1 .
\]
Since $\overline\Omega$ is a compact subset of $\Omega'=\bigcup_{r<1}\Omega'_r$, we have $\overline\Omega\subset\Omega'_r$ for $r$
close to $1$, and Step~1 gives $M(\Omega)\le M(\Omega'_r)\le M(\Omega')-m$.
\end{proof}

To pass the monotonicity property from $M$ to $M-N$, we need two standard facts about Dirichlet eigenvalues.

\begin{lemma}\label{lem:eigenvalues} The following statements hold.
\begin{enumerate}[label=\textup{(\roman*)}]
\item Let $\Omega\subset\Omega'$ be bounded domains with $\Omega'\setminus\overline\Omega\ne\emptyset$. Then
$\lambda_j(\Omega')<\lambda_j(\Omega)$ for all $j\in\N$.
\item Let $(\Omega_t)_{t\in[a,b]}$ be Jordan domains with $\overline{\Omega_s}\subset\Omega_t$ for $s<t$,
$\bigcup_{s<t}\Omega_s=\Omega_t$ for $t>a$, and $\bigcap_{s>t}\Omega_s=\overline{\Omega_t}$ for $t<b$. Then
$t\mapsto\lambda_j(\Omega_t)$ is continuous and strictly decreasing for every $j$, and
\begin{equation}\label{eq:countjumps}
N(\Omega_b)-N(\Omega_a)=\sum_{t\in(a,b]}m(\Omega_t),
\end{equation}
where only finitely many terms are different from zero.
\end{enumerate}
\end{lemma}

\begin{proof}
(i) By the min-max principle $\lambda_j(\Omega')\le\lambda_j(\Omega)$. Suppose for the sake of a contradiction that equality holds, and let
$E\subset H_0^1(\Omega)\subset H_0^1(\Omega')$ be spanned by the first $j$ eigenfunctions of $-\Delta_\Omega$. There is
$u\in E\setminus\{0\}$ orthogonal to the first $j-1$ eigenfunctions of $-\Delta_{\Omega'}$. Its Rayleigh quotient is at least
$\lambda_j(\Omega')$ and at most $\lambda_j(\Omega)=\lambda_j(\Omega')$, so $u$ is an eigenfunction of $-\Delta_{\Omega'}$. But since
$u$ vanishes on the non-empty open set $\Omega'\setminus\overline\Omega$ and $\Omega'$ is connected, unique continuation gives
$u=0$, a contradiction.

(ii) Strict monotonicity follows from (i), since $\Omega_t\setminus\overline{\Omega_s}\ne\varnothing$ for $s<t$: otherwise the
non-empty bounded set $\Omega_t=\overline{\Omega_s}$ would be open and closed in $\C$. Choose $R>0$ with $\overline{\Omega_b}\subset D_R$. As $s\nearrow t$, the compact
sets $\overline{D_R}\setminus\Omega_s$ decrease to $\overline{D_R}\setminus\Omega_t$. As $s\searrow t$, they increase, and their
union $\overline{D_R}\setminus\overline{\Omega_t}$ is dense in $\overline{D_R}\setminus\Omega_t$ because $\partial\Omega_t$ is a
Jordan curve. In both cases $\overline{D_R}\setminus\Omega_s\to\overline{D_R}\setminus\Omega_t$ in the Hausdorff metric, and all
sets $\overline{D_R}\setminus\Omega_s$ are connected. By \v{S}ver\'ak's theorem, see \cite[Theorem~3.4.14]{HenrotPierre}, this implies that $\Omega_s$ $\gamma$-converges to $\Omega_t$, that is,
$(-\Delta_{\Omega_s})^{-1}f\to(-\Delta_{\Omega_t})^{-1}f$ in $L^2(D_R)$ for every $f\in L^2(D_R)$, where functions are extended
by zero. Since all domains are contained in $D_R$, this convergence holds in operator norm, and hence
$\lambda_j(\Omega_s)\to\lambda_j(\Omega_t)$ for every $j$, see \cite[Remark~3.5.2]{HenrotPierre}.
Finally, by continuity and strict monotonicity, for each $j$ there is at most one $t\in(a,b]$ with $\lambda_j(\Omega_t)=k^2$, and
there is one if and only if $\lambda_j(\Omega_b)\le k^2<\lambda_j(\Omega_a)$. This is \eqref{eq:countjumps}.
\end{proof}

Combining Proposition~\ref{prop:nested} with Lemma~\ref{lem:eigenvalues} (ii), we obtain the form of the monotonicity principle that we use in the proof of Theorem~\ref{thm:main}, namely that $M-N$ is non-decreasing along an increasing family of analytic Jordan domains.

\begin{lemma}\label{lem:chain}
Let $(\Omega_t)_{t\in[a,b]}$ be analytic Jordan domains which satisfy the assumptions of Lemma~\ref{lem:eigenvalues}\,(ii). Then
\[
M(\Omega_b)- N(\Omega_b) \ge M(\Omega_a) -N(\Omega_a).
\]
\end{lemma}

\begin{proof}
Let $t_1<\dots<t_p$ be the points $t\in(a,b]$ with $m(\Omega_t)\ge1$, and let $t_0:=a$. By Proposition~\ref{prop:nested},
$M(\Omega_{t_i})-M(\Omega_{t_{i-1}})\ge m(\Omega_{t_i})$ for $i=1,\dots,p$ and $M(\Omega_b)\ge M(\Omega_{t_p})$. Summing up and
using \eqref{eq:countjumps} gives 
\begin{align*}
   M(\Omega_b)-M(\Omega_a) &\geq  \sum_{i=1}^p (M(\Omega_{t_i})-M(\Omega_{t_{i-1}}) )\\
   &\geq \sum_{i=1}^p m(\Omega_{t_i})  = N(\Omega_b)-N(\Omega_a) 
\end{align*}
and thus, after rearranging, the claim.
\end{proof}

\section{The disk}\label{sec:disk}

We recall the facts about the zeros of the Bessel function with respect to its order which we need and compute the boundary monodromy of the disk explicitly. 

\begin{proposition}[\cite{BaurDisk}]\label{prop:disk_input}
Let $x>0$.
\begin{enumerate}[label=\textup{(\roman*)}]
\item The function $\nu\mapsto J_\nu(x)$, $\nu\in\C$, has infinitely many zeros. They are real and simple, and they can be
enumerated as $\nu_1(x)>\nu_2(x)>\dots$\,.
\item The Jacobi operator $T_x$ from \eqref{eq:Tx} is self-adjoint with compact resolvent. Its eigenvalues are simple, and they are exactly the numbers
$\nu_m(x)$, $m\in\N$.
\item For $R>0$ and $\lambda>0$ the exact Weyl formula \eqref{eq:disk} holds, and the series in \eqref{eq:disk} converges.
\end{enumerate}
\end{proposition}

Part (i) is \cite[Lemma~\DiskLemBessel]{BaurDisk}, part (ii) is contained in \cite[Remark~\DiskRemJacobi]{BaurDisk}, and part (iii) is \cite[Theorem~\DiskThmWeyl]{BaurDisk}.

\begin{lemma}[Monodromy of the disk]\label{lem:disk}
Let $R>0$ and $x=kR$. Then $U_{D_R}$ is unitarily equivalent to $e^{2\pi iT_x}$. Consequently, the eigenphases of $U_{D_R}$ are
the non-zero numbers among $2\pi\{\nu_m(x)\}$, $m\in\N$, and
\[
M(D_R)=\frac{x^2}4-\sum_{m=1}^\infty\{\nu_m(x)\}=N(D_R).
\]
\end{lemma}

\begin{proof}
Let $\gamma(\varphi)=Re^{i\varphi}$. By \eqref{eq:cA},
$$\cA(\gamma'(\varphi))=-\frac{ik}{2}(\gamma'(\varphi)S^*+\overline{ \gamma'(\varphi)}S)=\frac x2(e^{i\varphi}S^*-e^{-i\varphi}S).$$ Let $\mathsf N$ be the number operator,
$\mathsf Ne_n=ne_n$, with its natural domain in $\HH$. Since $e^{i\varphi\mathsf N}e_n=e^{in\varphi}e_n$ and $Se_n=e_{n+1}$, we have
$e^{-i\varphi\mathsf N}Se^{i\varphi\mathsf N}e_n=e^{in\varphi}e^{-i(n+1)\varphi}e_{n+1}=e^{-i\varphi}Se_n$ for all $n\in\N_0$, i.e.~$e^{-i\varphi\mathsf N}Se^{i\varphi\mathsf N}=e^{-i\varphi}S$, and by taking adjoints
$e^{-i\varphi\mathsf N}S^*e^{i\varphi\mathsf N}=e^{i\varphi}S^*$. Therefore,
\[
\cA(\gamma'(\varphi))=e^{-i\varphi\mathsf N}\,A_x\,e^{i\varphi\mathsf N},\qquad A_x:=\frac x2(S^*-S).
\]
The operator $\mathsf N-iA_x$ is self-adjoint on the domain of $\mathsf N$, as $iA_x$ is bounded and self-adjoint. For $v$ in this domain, $\varphi\mapsto e^{-i\varphi\mathsf N}e^{i\varphi (\mathsf N-iA_x)}v$ is differentiable with derivative
$e^{-i\varphi\mathsf N} A_x e^{i\varphi (\mathsf N-iA_x)}v=\cA(\gamma'(\varphi)) e^{-i\varphi\mathsf N}e^{i\varphi (\mathsf N-iA_x)}v$.
Thus this function and $\varphi\mapsto W_\gamma(\varphi)v$ solve the same differential equation with the same initial value
$v$. Their difference has constant norm, since $\cA(\gamma')$ is skew-adjoint, so the two functions coincide. As the domain of
$\mathsf N$ is dense in $\HH$ and all operators involved are bounded, we conclude that
$W_\gamma(\varphi)=e^{-i\varphi\mathsf N}e^{i\varphi (\mathsf N-iA_x)}$, and since $e^{-2\pi i\mathsf N}=I$,
\[
V_\gamma=e^{2\pi i(\mathsf N-iA_x)}.
\]
Let $\Xi\colon\ell^2(\N)\to\HH$ be the unitary operator $(\Xi u)_n:=(-i)^nu_{n+1}$, $n\in\N_0$. For $u$ in the domain of $T_x$ and $w:=\Xi u$ we have, with $w_{-1}:=0$ and $u_0:=0$,
\begin{align*}
((\mathsf N-iA_x)w)_n&=nw_n-\frac{ix}2\,w_{n+1}+\frac{ix}2\,w_{n-1}\\
&=(-i)^n\Bigl(n u_{n+1}-\frac x2\,u_{n+2}-\frac x2\,u_n\Bigr)\\
&=-(-i)^n((T_x+I)u)_{n+1}   \\
&=(-\Xi(T_x+I)u)_{n}
\end{align*}
for all $n\in\N_0$. In other words, $(\mathsf N-iA_x)\,\Xi=-\Xi\,(T_x+I)$ on the domain of $T_x$. Since $\Xi$ maps the domain of
$T_x$ onto the domain of $\mathsf N$, this means that $\mathsf N-iA_x=-\Xi\,(T_x+I)\,\Xi^*$ as self-adjoint operators. As $\Xi$
is unitary and $e^{-2\pi i}=1$, it follows that
$$V_\gamma=e^{2\pi i(\mathsf N-iA_x)}=\Xi\,e^{-2\pi i(T_x+I)}\,\Xi^*=\Xi\,e^{-2\pi iT_x}\,\Xi^*$$ and $U_{D_R}=V_\gamma^*$ is unitarily equivalent to
$e^{2\pi iT_x}$. By Proposition~\ref{prop:disk_input}\,(ii), the eigenvalues of $U_{D_R}$ are $e^{2\pi i\nu_m(x)}$, $m\in\N$, which
gives the assertion on the eigenphases and $$\Theta(U_{D_R})=2\pi\sum_{m=1}^\infty\{\nu_m(x)\}.$$
The last identity is then Proposition~\ref{prop:disk_input}\,(iii) with $\lambda=k^2$.
\end{proof}

\section{Proof of Theorem~\texorpdfstring{\ref{thm:main}}{1.1}}\label{sec:proof}

\begin{proof}[Proof of Theorem~\ref{thm:main} for analytic Jordan domains]
Let $\Omega$ be an analytic Jordan domain. By Corollary~\ref{cor:analytic}, $U_\Omega-I\in\cS_1$ and $\Theta(U_\Omega)<\infty$,
and we have to show $M(\Omega)=N(\Omega)$.

\emph{Lower bound.} Let $(\Omega_r)_{r\in[0,1]}$ be a radial family of $\Omega$. By Corollary~\ref{cor:analytic} and since
$\lambda_1(\Omega_r)\to\infty$ as $r\to0$, there is $r_0>0$ with $M(\Omega_{r_0})=N(\Omega_{r_0})=0$. The family
$(\Omega_r)_{r\in[r_0,1]}$ satisfies the assumptions of Lemma~\ref{lem:chain}, which gives
\begin{align*}
    M(\Omega) - N(\Omega) \geq M(\Omega_{r_0})-N(\Omega_{r_0})=0,
\end{align*}
hence $M(\Omega)\ge N(\Omega)$.

\emph{Upper bound.} Choose $R>0$ with $\overline\Omega\subset D_R$, and let $(\Omega_t)_{t\in[\rho,1]}$ be the family from
Step~1 of the proof of Proposition~\ref{prop:nested} with $\Omega'=D_R$. It satisfies the assumptions of Lemma~\ref{lem:chain}.
Together with Lemma~\ref{lem:disk},
\[
M(\Omega)-N(\Omega)\le M(D_R)-N(D_R)=0 .\qedhere
\]
\end{proof}

It remains to extend the result to general rectifiable Jordan domains. For this, we approximate $\partial \Omega$ from outside by level curves of an exterior conformal map. We first recall how an exterior conformal map is constructed.

Let $\Omega$ be a rectifiable Jordan domain and fix $z_0\in\Omega$. By the Jordan curve theorem, $\C\setminus\overline\Omega$ is
connected, so $G:=\{(z-z_0)^{-1}:z\in\C\setminus\overline\Omega\}\cup\{0\}$ is a bounded domain. Its complement in the Riemann
sphere is the image of the connected set $\overline\Omega$ under the M\"obius transformation $z\mapsto(z-z_0)^{-1}$. Hence $G$
is simply connected, and by the Riemann mapping theorem \cite[Chapter~6, Theorem~1]{Ahlfors} there is a conformal map $h$ of
$\D$ onto $G$ with $h(0)=0$. Then $\psi(w):=z_0+1/h(1/w)$ is a conformal map of $\{w\in\C:|w|>1\}$ onto
$\C\setminus\overline\Omega$ with $\psi(w)\to\infty$ as $w\to\infty$.

\begin{lemma}\label{lem:exterior}
Let $\Omega$ be a rectifiable Jordan domain and let $\psi$ be a conformal map from $\{w\in\C:|w|>1\}$ onto
$\C\setminus\overline\Omega$ with $\psi(w)\to\infty$ as $w\to\infty$. For $t>1$ let $\gamma^t(\varphi):=\psi(te^{i\varphi})$.
\begin{enumerate}[label=\textup{(\roman*)}]
\item For $t>1$, $\gamma^t$ is a positively oriented regular analytic Jordan curve. Its interior $\Omega^t$ is an analytic Jordan
domain, $\overline\Omega\subset\Omega^s$ and $\overline{\Omega^s}\subset\Omega^t$ for $1<s<t$, and
$\bigcap_{t>1}\Omega^t=\overline\Omega$. Moreover,
$\partial_t\gamma^t\times\partial_\varphi\gamma^t=t\,|\psi'(te^{i\varphi})|^2>0$.
\item $\psi$ extends continuously to $\{|w|\ge1\}$, the curve $\gamma^1(\varphi):=\psi(e^{i\varphi})$ is a positively oriented
absolutely continuous parametrization of $\partial\Omega$, and
\[
\int_0^{2\pi}\bigl|(\gamma^t)'(\varphi)-(\gamma^1)'(\varphi)\bigr|\,\dd\varphi\to 0\qquad\text{as }t\searrow1 .
\]
\end{enumerate}
\end{lemma}

\begin{proof}
Fix $z_0\in\Omega$ and put $h(w)=(\psi(1/w)-z_0)^{-1}$ for $0<|w|<1$ and $h(0)=0$. Then $h$ is a conformal map of $\D$ onto the
interior $G$ of the Jordan curve $\{(z-z_0)^{-1}:z\in\partial\Omega\}$, which is rectifiable since $z\mapsto(z-z_0)^{-1}$ is
Lipschitz continuous on $\partial\Omega$, and
\begin{equation}\label{eq:inversion}
\gamma^t(\varphi)=\psi(te^{i\varphi})=z_0+\frac1{h(t^{-1}e^{-i\varphi})}\qquad\text{for }t>1 .
\end{equation}

(i) Since $\psi$ is holomorphic and injective, $\psi'$ has no zeros. Hence $\gamma^t$ is a regular analytic Jordan curve, and
$\partial_t\gamma^t\times\partial_\varphi\gamma^t
=\im\bigl(\overline{e^{i\varphi}\psi'(te^{i\varphi})}\cdot it\,e^{i\varphi}\psi'(te^{i\varphi})\bigr)=t |\psi'(te^{i\varphi})|^2>0$.
The sets $\overline\Omega\cup\psi(\{1<|w|<t\})$ and $\psi(\{|w|>t\})$ are disjoint and open, the first set is bounded, and the
union of both sets is the complement of the curve $\gamma^t$. Indeed, the second set is open by the open mapping theorem, and the complement of the first set is
$\psi(\{|w|\ge t\})=\{z_0+1/\zeta:\zeta\in K\setminus\{0\}\}$ with the compact set $K=h(\{|w|\le1/t\})$, which contains a
neighbourhood of $0$. Hence $\psi(\{|w|\ge t\})$ is closed and contains the complement of a disk, which shows that $\overline\Omega\cup\psi(\{1<|w|<t\})$ is open and bounded. By the Jordan curve theorem,
\begin{equation}\label{eq:interior}
\Omega^t=\overline\Omega\cup\psi(\{1<|w|<t\}) .
\end{equation}
This gives $\overline\Omega\subset\Omega^s$ and $\overline{\Omega^s}\subset\Omega^t$ for $1<s<t$ and
$\bigcap_{t>1}\Omega^t=\overline\Omega$, and $\Omega^t$ is an analytic Jordan domain because its boundary is a regular analytic
Jordan curve. Finally, since $h$ is injective with $h(0)=0$, we have $h(w)=w g(w)$ with a holomorphic function $g$ without zeros in $\D$. The winding number of the curve $\varphi \mapsto h(t^{-1} e^{i\varphi})$ around $0$ is therefore
\[
\frac1{2\pi i}\int_{|w|=t^{-1}}\frac{h'(w)}{h(w)}\,\dd w
=\frac1{2\pi i}\int_{|w|=t^{-1}}\Bigl(\frac1w+\frac{g'(w)}{g(w)}\Bigr)\dd w=1 .
\]
Replacing $\varphi$ by $-\varphi$ and passing to the
reciprocal each change the sign of the winding number, so by \eqref{eq:inversion}, $\gamma^t$ has winding number $1$ around
$z_0$. Thus $\gamma^t$ is positively oriented.

(ii) We use two properties of $h$. First, since $G$ is a Jordan domain, $h$ extends to a continuous injective map of
$\overline\D$ \cite[Theorem~2.6]{Pommerenke}. Since $\overline\D$ is compact, this extension is a homeomorphism of $\overline\D$
onto $h(\overline\D)=\overline G$, and it maps the unit circle onto $\partial G$. Second, since $\partial G$ is rectifiable, $h'$ belongs to the Hardy space $H^1(\mathbb{D})$, see
\cite[Theorem~3.12]{Duren}, \cite[Theorem~6.8]{Pommerenke}. Consequently, there is a function $h'(e^{i\cdot})\in L^1(0,2\pi)$
such that $h'(\rho e^{i\cdot})\to h'(e^{i\cdot})$ in $L^1(0,2\pi)$ as $\rho\nearrow1$ \cite[Theorem~2.6]{Duren}. 

Fix $T>1$. The extended function $h$ is continuous and injective with $h(0)=0$. Hence it has no zeros on the
compact set $\{\frac1T\le|w|\le1\}$. Therefore, by \eqref{eq:inversion}, $\psi$ extends continuously via $h$ to $\{|w|\ge1\}$, the
curve $\gamma^1(\varphi)=z_0+1/h(e^{-i\varphi})$ maps $[0,2\pi)$ bijectively onto $\partial\Omega$, and $\gamma^t\to\gamma^1$
uniformly as $t\searrow1$. For $t\in(1,T]$ and $\rho=1/t$, differentiating \eqref{eq:inversion} gives
\[
(\gamma^t)'(\varphi)=\frac{i\rho e^{-i\varphi}}{h(\rho e^{-i\varphi})^2}  \cdot h'(\rho e^{-i\varphi}).
\]
Here the first factor on the right-hand side is uniformly bounded with respect to $ \varphi\in [0,2\pi)$ and $\rho \in [1/T,1)$ and converges uniformly to $\frac{ie^{-i\varphi}}{h(e^{-i\varphi})^2}$ as $\rho\nearrow1$. For the second factor, we have seen that $h'(\rho e^{-i\cdot})\to h'(e^{-i\cdot})$ in $L^1(0,2\pi)$ as $\rho\nearrow1$. Hence 
$$(\gamma^t)'\to g:=\frac{ie^{-i\cdot}}{h(e^{-i\cdot})^2}\,h'(e^{-i\cdot})$$
in $L^1(0,2\pi)$ as $t\searrow1$. Letting now $t\searrow1$ in $\gamma^t(\varphi)=\gamma^t(0)+\int_0^\varphi(\gamma^t)'(s)\,\dd s$, we obtain
$\gamma^1(\varphi)=\gamma^1(0)+\int_0^\varphi g(s)\,\dd s$. Thus $\gamma^1$ is an absolutely continuous parametrization of
$\partial\Omega$ with $(\gamma^1)'=g$ almost everywhere, and
$\int_0^{2\pi}|(\gamma^t)'-(\gamma^1)'|\,\dd\varphi\to0$ as $t\searrow1$.

Finally, the map $(t,\varphi)\mapsto\gamma^t(\varphi)$ is continuous on $[1,T]\times[0,2\pi]$ and does not take the
value $z_0$. Hence $\gamma^1$ has the same winding number around $z_0\in\Omega$ as the curves $\gamma^t$ with $t>1$, namely
$1$, and thus $\gamma^1$ is positively oriented.
\end{proof}

\begin{proof}[Proof of Theorem~\ref{thm:main} in the general case]
Let $\Omega$ be a rectifiable Jordan domain, and let $\gamma^t$, $\Omega^t$ be as in Lemma~\ref{lem:exterior}. Fix $T>1$.

\emph{Step 1: Construction of a positive path with Lemma~\ref{lem:exterior}.} Let $R_t$, $t\in(1,T]$, be the solution of $\partial_tR_t=\cA(\partial_t\gamma^t(0))\,R_t$ with $R_T=I$. Put $U_t:=R_t^*V_{\gamma^t}^*R_t$ for $t\in(1,T]$. By Lemma~\ref{lem:curvature}, applied on
$[s,T]$ for every $s\in(1,T)$, and Lemma~\ref{lem:exterior}\,(i), we have \eqref{eq:path} on $(1,T]$ with $Q_t\ge0$ continuous
in trace norm and
\[
\int_s^t\tr Q_\tau\,\dd\tau=\frac{k^2}2\int_s^t\!\!\int_0^{2\pi}\tau\,|\psi'(\tau e^{i\varphi})|^2\,\dd\varphi\,\dd\tau
=\frac{k^2}2\bigl(|\Omega^t|-|\Omega^s|\bigr),\qquad1<s\le t\le T .
\]
Here the last equality follows from \eqref{eq:interior}, since $|\psi'|^2$ is the Jacobian of $\psi$.
By Lemma~\ref{lem:exterior}\,(i), the sets $\Omega^s$ decrease to $\overline\Omega$ as $s\searrow1$, hence
$|\Omega^s|\to|\overline\Omega|$. Moreover, $|\overline\Omega|=|\Omega|$, because a rectifiable curve is a Lebesgue null set. Therefore the estimate $\|U_t-U_s\|_1\le\frac{k^2}2(|\Omega^t|-|\Omega^s|)$, see \eqref{eq:tracebound},
shows that $U_s$ converges in trace norm as $s\searrow1$. We denote the limit by $U_1$. As $U_T-I\in\cS_1$ by
Corollary~\ref{cor:analytic}, we have $U_1-I\in\cS_1$, and $t\mapsto U_t$ is a positive path on $[1,T]$ with
$\int_1^t\tr Q_\tau\,\dd\tau=\frac{k^2}2(|\Omega^t|-|\Omega|)$.

\emph{Step 2: Identifying $U_1$ with $U_\Omega$.} By Lemma~\ref{lem:exterior}\,(ii) and Lemma~\ref{lem:transport}\,(i),
$V_{\gamma^t}\to V_{\gamma^1}$ in operator norm as $t\searrow1$. In particular $V_{\gamma^1}-I$ is compact. Since $U_t$ is
unitarily equivalent to $V_{\gamma^t}^*$ and $U_t\to U_1$, Lemma~\ref{lem:stability}\,(iii) shows that $U_1$ and
$U_\Omega=V_{\gamma^1}^*$ have the same eigenphases, including multiplicities. Therefore, $\Theta(U_\Omega)=\Theta(U_1)$ and since both operators are unitary and thus normal, it also follows that
$\|U_\Omega-I\|_1 = \sum_j |e^{i\theta_j}-1|=\|U_1-I\|_1<\infty$. By Corollary~\ref{cor:analytic},
$n_\alpha(U_t)\le\frac{\pi k^2|\Omega^T|}{4\alpha}$ for $t\in(1,T]$, and by Lemma~\ref{lem:stability}\,(ii) this bound also holds for
$t=1$. Hence $\Theta(U_1)<\infty$ and so $\Theta(U_\Omega)<\infty$.

\emph{Step 3: Conclusion.} For the positive path of Step~1, the function $\mu$ of Proposition~\ref{prop:bookkeeping} is
$\mu(t)=M(\Omega^t)-M(\Omega)$. Since $\mu$ is integer-valued and right-continuous with $\mu(1)=0$, there is $\varepsilon>0$
with $M(\Omega)=M(\Omega^t)$ for $t\in[1,1+\varepsilon)$. The domains $\Omega^t$ are analytic Jordan domains, for which the
theorem has already been proved. Hence, for all $t\in(1,1+\varepsilon)$,
\[
M(\Omega)=N(\Omega^t).
\]
Finally, by Lemma~\ref{lem:exterior}\,(i) and \eqref{eq:interior}, the family $(\Omega^t)_{t\in[1,T]}$ with $\Omega^1:=\Omega$
satisfies the assumptions of Lemma~\ref{lem:eigenvalues}\,(ii). Hence, by \eqref{eq:countjumps},
\[
N(\Omega^t)-N(\Omega)=\sum_{s\in(1,t]}m(\Omega^s),\qquad t\in(1,T],
\]
where only finitely many of the numbers $m(\Omega^s)$, $s\in(1,T]$, are different from zero. Thus $N(\Omega^t)=N(\Omega)$ for
all $t>1$ sufficiently close to $1$. Note that $m(\Omega)$ does not enter, so this also holds if $k^2$ is an eigenvalue of
$-\Delta_\Omega$. We conclude that $M(\Omega)=N(\Omega)$, which is \eqref{eq:main}.
\end{proof}

\begin{remark}\label{rem:nodisk}
Without Lemma~\ref{lem:disk}, the arguments of the proofs above would give just the inequality
\[
N_\Omega(\lambda)\le\frac{|\Omega|}{4\pi}\lambda-\frac1{2\pi}\sum_j\theta_j(\lambda)
\]
for rectifiable Jordan domains $\Omega$ instead of \eqref{eq:main}. It is the reverse inequality which requires the disk as an exactly solvable domain into which $\Omega$ can be embedded.
\end{remark}

\begin{remark}
In the proof above, rectifiability of $\partial\Omega$ enters in exactly three places. First, the definition of $U_\Omega$ requires an absolutely continuous parametrization of $\partial\Omega$. Second, we used $|\overline\Omega|=|\Omega|$ in Step~1 of the proof above. Finally, rectifiability of $\partial\Omega$ guarantees the existence of an $L^1$-limit of $h'$ in the proof of Lemma \ref{lem:exterior}~(ii) and thus implies norm convergence of the boundary monodromies $V_{\gamma^t} \to V_{\gamma^1}$ in Step~2 of the proof above.
\end{remark}

\appendix
\section{A reflection lemma}\label{app:reflection}

In the proof of Proposition~\ref{prop:nested} we used the Schwarz reflection principle in the following form.

\begin{lemma}\label{lem:reflection}
Let $r_0\in(0,1)$, and let $H:\{r_0<|w|<1\} \to \mathbb{D}$ be holomorphic and injective with $|H(w)|\to1$ as $|w|\to1$. Then
there is $r_1\in(r_0,1)$ such that $H$ extends to a holomorphic and injective function in $\{r_0<|w|<1/r_1\}$. The extension
maps the unit circle onto itself and $\{1<|w|<1/r_1\}$ into $\{|\zeta|>1\}$.
\end{lemma}

\begin{proof}
Since $|H(w)|\to1$ as $|w|\to1$, there is $r_1\in(r_0,1)$ such that $H$ has no zeros in $\{r_1\le|w|<1\}$. Then $\log|H|$ is
harmonic in $\{r_1<|w|<1\}$ and tends to zero as $|w|\to1$. By the reflection principle
\cite[Chapter~4, \S6.5 and Chapter~6, \S1.3]{Ahlfors}, $H$ extends to a holomorphic function in $\{r_0<|w|<1/r_1\}$ which satisfies
\[
H(1/\overline w)=1/\overline{H(w)},\qquad r_1<|w|<1/r_1 .
\]
By this identity, the extension maps the unit circle into itself and $\{1<|w|<1/r_1\}$ into $\{|\zeta|>1\}$, and it is injective
in $\{1<|w|<1/r_1\}$, because $H$ is injective in $\{r_1<|w|<1\}$. Since points inside, on and outside the unit circle are thus
mapped to points inside, on and outside the unit circle, respectively, it remains to show that the extension of $H$ is injective and surjective on the unit circle.

Suppose that the extension takes the same value $\zeta_0$ at two different points $w_1$, $w_2$ of the unit circle. Since
non-constant holomorphic maps are open, every $\zeta\in\D$ sufficiently close to $\zeta_0$ has a preimage close to $w_1$ and a
preimage close to $w_2$. Both lie in $\{r_0<|w|<1\}$, which contradicts the injectivity of $H$ there. Hence the extension is
injective. In the same way, if $w_0$ is a point of the unit circle, then every point of the unit circle sufficiently close to
$H(w_0)$ has a preimage close to $w_0$, which must lie on the unit circle. Thus the image of the unit circle is an open subset
of the unit circle. Since it is also compact, it is the whole unit circle.
\end{proof}

\section*{Acknowledgements}

The author thanks Rupert Frank, Simon Larson, David Sher, Joachim Stubbe and Timo Weidl for helpful discussions and comments.

\section*{AI usage declaration}

The author acknowledges the use of Claude Fable 5.2 for discussions on mathematical reasoning, creating proof drafts, and for reviewing and editing the text. All AI-assisted arguments were independently checked by the author, who takes full responsibility for the content of the article.

\end{document}